\documentclass[a4paper,fleqn]{cas-sc}

\ExplSyntaxOn
\cs_if_exist:NT \l_keys_key_str
  { \keys_define:nn { cas / fig } { unknown .code:n = { \tl_set:Nx \l_fig_pos_tl { \l_keys_key_str } } } }
\ExplSyntaxOff

\usepackage{subfiles}

\usepackage[numbers]{natbib}

\usepackage{placeins}

\usepackage{graphicx}
\usepackage[mathscr]{euscript}
\usepackage{color,amsmath,amssymb,mathrsfs}
\usepackage{algorithmic,algorithm}
\usepackage{tikz}

\makeatletter
\renewcommand{\ftype@table}{1}
\makeatother

\usepackage{pgfplots}
\usepgfplotslibrary{groupplots}
\pgfplotsset{compat=1.16}

\usepackage{xcolor,booktabs,arydshln}
\usetikzlibrary{calc}
\usetikzlibrary{external}\tikzset{external/mode=graphics if exists}
\newcommand{\mapfigdir}{figures/}\newcommand{\regfigdir}{figures/}\newcommand{\areafigdir}{figures/}
\newcommand{\meshfigdir}{figures/}\newcommand{\lgfigdir}{figures/}\newcommand{\wsDir}{figures/}
\newcommand{\apfigdir}{figures/}\newcommand{\galfigdir}{figures/}

\usepackage{silence}
\usepackage{upgreek}
\usepackage{multirow}
\usepackage{mathtools}
\usepackage[normalem]{ulem}
\usepackage{url}

\ExplSyntaxOn
\keys_set:nn { stm / mktitle } { nologo }
\ExplSyntaxOff

\definecolor{utorange}{rgb}{0.8,0.33,0.}
\definecolor{themec}{RGB}{51,108,121}
\definecolor{darkred}{rgb}{.6,.1,.1}
\definecolor{darkblue}{rgb}{.1,.1,.9}
\definecolor{greenback}{rgb}{.19,.94,.13}
\definecolor{orange}{rgb}{.76,.39,.13}
\definecolor{grass}{rgb}{.19,.64,.13}
\definecolor{sierp}{RGB}{209,28,209}
\definecolor{bgorange}{rgb}{1.,.95,.78}
\definecolor{grassgreen}{RGB}{92,135,39}
\definecolor{thinbox}{rgb}{.7,.8,1.}

\renewcommand{\vec}[1]{{\mathchoice
                     {\mbox{\boldmath$\displaystyle{#1}$}}
                     {\mbox{\boldmath$\textstyle{#1}$}}
                     {\mbox{\boldmath$\scriptstyle{#1}$}}
                     {\mbox{\boldmath$\scriptscriptstyle{#1}$}}}}
\newcommand{\mat}[1]{\mathbf{{#1}}}

\newcommand\restr[2]{{
  \left.\kern-\nulldelimiterspace
  {#1}\vphantom{\big|} \right|_{#2}}}

\newcommand{\R}{\mathbb{R}}

\newcommand{\A}{\mathcal{A}}
\newcommand{\B}{\mathcal{B}}
\newcommand{\C}{\mathcal{C}}

\newcommand{\bit}{\begin{itemize}}
\newcommand{\eit}{\end{itemize}}
\newcommand{\bdm} {\begin{displaymath}}
\newcommand{\edm} {\end{displaymath}}

\newcommand{\gbf}[1]{\boldsymbol{#1}}
\newcommand{\bs}[1]{\ensuremath{\boldsymbol{#1}}}

\newcommand{\edot}{\dot{\gbf{\varepsilon}}}

\newcommand{\secinve}{\edot_\mathrm{II}}

\renewcommand{\vec}[1]{\gbf{#1}}

\newcommand{\uu}{\ensuremath{\vec{u}}}

\renewcommand{\matrix}[1] {\ensuremath{\boldsymbol{#1}}}

\newcommand{\Gammab}{\Gamma_{\!\mbox{\scriptsize $b$}}}
\newcommand{\Gammat}{\Gamma_{\!\mbox{\scriptsize $t$}}}
\newcommand{\Gammag}{\Gamma_{\!\mbox{\scriptsize $g$}}}
\newcommand{\Gammaf}{\Gamma_{\!\mbox{\scriptsize $f$}}}

\newcommand{\dd}{\mathrm{d}}

\newcommand{\subuptext}[1]{\mbox{\scriptsize{#1}}} 

\newcommand{\hice}{h_{\subuptext{ice}}}
\newcommand{\Tstar}{T_{\subuptext{p}}}
\newcommand{\uobs}{\uu^{\subuptext{obs}}}

\newcommand{\Jinf}{\mathcal{J}}
\newcommand{\Hinf}{\mathcal{H}}
\newcommand{\Ginf}{\mathcal{G}}

\newcommand{\Finf}{\mathcal{F}}
\newcommand{\FTinf}{\mathcal{F}^T}
\newcommand{\Winf}{\mathcal{W}}

\newcommand{\Hdisc}{\mat{H}}

\newcommand{\Mdisc}{\mat{M}}

\newcommand{\Phidisc}{\mat{\Phi}}
\newcommand{\Mdiscinv}{\mat{M}^{-1}}
\newcommand{\logcholparam}{Z}
\newcommand{\Ldisc}{\mat{\logcholparam}}
\newcommand{\Idisc}{\mat{I}}
\newcommand{\Tdisc}{\mat{T}}

\newcommand{\Iitalic}{\ensuremath{\matrix{I}}}
\newcommand{\Jitalic}{\ensuremath{{J}}}

\newcommand{\mvec}{\mathbf{m}}
\newcommand{\cvec}{\mathbf{c}}
\newcommand{\xivec}{\boldsymbol{\xi}}
\newcommand{\yvec}{\mathbf{y}}
\newcommand{\omegavec}{\vec{\omega}}
\newcommand{\thetavec}{\vec{\theta}}

\newcommand{\minf}{m}

\newcommand{\Hmisinf}{\Hinf^{\subuptext{mis}}}
\newcommand{\Hreginf}{\Hinf^{\subuptext{reg}}}
\newcommand{\Hmisdisc}{\Hdisc^{\subuptext{mis}}}
\newcommand{\Hregdisc}{\Hdisc^{\subuptext{reg}}}

\newcommand{\Jmisinf}{\Jinf^{\subuptext{mis}}}
\newcommand{\Jreginf}{\Jinf^{\subuptext{reg}}}
\newcommand{\HGNmisinf}{\Hinf^{\subuptext{mis}}}
\newcommand{\HGNmisdisc}{\Hdisc^{\subuptext{mis}}}
\newcommand{\Hsurrmisinf}{\Hinf^{\subuptext{mis},\subuptext{surr}}}
\newcommand{\Fsurinf}{\Finf^{\subuptext{surr}}}
\newcommand{\Asurinf}{\A^{\subuptext{surr}}}
\newcommand{\Bsurinf}{\B^{\subuptext{surr}}}
\newcommand{\Csurinf}{\C^{\subuptext{surr}}}
\newcommand{\Jmisdisc}{\Jitalic^{\subuptext{mis}}}
\newcommand{\Jregdisc}{\Jitalic^{\subuptext{reg}}}
\newcommand{\Tmisdisc}{\Tdisc^{\subuptext{mis}}}

\newcommand{\HGNappmisdisc}{\widetilde{\Hdisc}^{\subuptext{mis}}}
\newcommand{\Happmisdisc}{\widetilde{\Hdisc}^{\subuptext{mis}}}
\newcommand{\Phiappdisc}{\widetilde{\Phidisc}}
\newcommand{\HGLRappdisc}{\widetilde{\Hdisc}^{\subuptext{GLR}}}
\newcommand{\Happmissymdisc}{\widetilde{\Hdisc}^{\subuptext{mis},\subuptext{sym}}}

\newcommand{\minfhat}{\widehat{\minf}}
\newcommand{\mvechat}{\widehat{\mvec}}

\newcommand{\epsvisc}{\varepsilon_{\subuptext{visc}}}
\newcommand{\epsmis}{\varepsilon_{\subuptext{mis}}}
\newcommand{\epsreg}{\varepsilon_{\subuptext{reg}}}
\newcommand{\epssym}{\varepsilon_{\subuptext{sym}}}

\newcommand{\epscoarsen}{\varepsilon_{\subuptext{coarsen}}}

\newcommand{\nprobe}{n_{\subuptext{probe}}}
\newcommand{\nsketch}{n_{\subuptext{sketch}}}
\newcommand{\nsketchtiny}{n_{\mathrm{sketch}}}
\newcommand{\lgorderindex}{p}%
\newcommand{\lgangleindex}{\ell}%
\newcommand{\lgbasisindex}{m}%
\newcommand{\regparam}{\gamma}
\newcommand{\cspike}{c_{\subuptext{spike}}}
\newcommand{\cpmp}{c_{\subuptext{pmp}}}

\newcommand{\lglevel}{K}

\newcommand{\muapriori}{\mu_{\subuptext{surr}}}
\newcommand{\Sigmaapriori}{\Sigma_{\subuptext{surr}}}

\newcommand{\runinheading}[1]{%
  \par\medskip\noindent\textit{#1.}%
}

\begin{document}

\title[mode = title]{Fast continental scale ice sheet inversion via high-rank \\ Laguerre-Gaussian 
 point spread function Hessian approximation}

\shorttitle{Ice sheet LGPSF Hessian approximation}
\shortauthors{N. Alger et~al.}

\author[1]{Nick Alger}[orcid=0000-0002-6232-4946]
\cormark[1]
\affiliation[1]{op={}, organization={Oden Institute for Computational Engineering and Sciences, The University of Texas at Austin}}

\author[2]{Tucker Hartland}[orcid=0000-0002-4638-3209]
\affiliation[2]{op={}, organization={Center for Applied Scientific Computing, Lawrence Livermore National Laboratory}}

\author[3]{Srinivas Eswar}[orcid=0000-0002-3418-7796]
\affiliation[3]{op={}, organization={Mathematics and Computer Science Division, Argonne National Laboratory}}

\author[4]{Noemi Petra}[orcid=0000-0002-9491-0034]
\affiliation[4]{op={}, organization={Department of Applied Mathematics, University of California, Merced}}

\author[1]{Omar Ghattas}[orcid=0000-0001-7742-2509]

\cortext[1]{Corresponding author: \texttt{nalger225@gmail.com}}

\date{November 2026}

\begin{abstract}
We present a Laguerre--Gaussian point spread function (LGPSF) method for constructing Hessian preconditioners for large-scale high-rank ice-sheet inverse problems. 
LGPSF models each Hessian impulse response (scaled Hessian row) as a linear combination of Laguerre--Gaussian (LG) modes in local ellipsoid coordinates, accommodating rapid spatial variation in impulse response scale and shape. We determine the model parameters for each Hessian row through ``row probing:'' small, independent least-squares fits which use Hessian-vector products with random vectors as training data. We demonstrate the method on inversion for basal friction beneath the Antarctic ice sheet using surface velocity observations and a nonlinear full-Stokes model.
At the L-curve selected regularization, inexact Newton-CG with LGPSF preconditioning achieved over 6 orders of magnitude in gradient reduction in 6.2 hours and 314 cumulative CG iterations, while conventional regularization preconditioning did not converge in its budget, achieving less than 2 orders of magnitude reduction in 44.6 hours and 3323 CG iterations.
At the solution, the condition number of the LGPSF preconditioned Gauss-Newton Hessian is $\kappa=190$ at 55 probes, compared to $\kappa=1.6 \times 10^6$ for regularization preconditioning.
Hessian approximation error remains stable across mesh refinements ranging from 163 thousand to 1.2 million basal degrees of freedom and across subproblems carved out from the continental domain with areas ranging from 0.28 to 11.95 million $\text{km}^2$.
The results indicate that the proposed LGPSF preconditioner is robust to mesh refinement and area expansion, and results in a much better conditioned Hessian and is much faster than widely-used regularization preconditioning. Taken together, these properties make converged solutions tractable for large-scale ice sheet inverse problems where they would otherwise be prohibitively expensive.

\end{abstract}


\maketitle

\section{Introduction}

The transport of ice from the interior of continental ice sheets toward the ocean is a major contributor to ice-sheet mass loss and sea-level rise~\cite{JoughinAlleyHolland12}. Ice flows under gravity through viscous deformation within the ice and sliding relative to the underlying bed. Basal friction controls the resistance to sliding at the ice--bed interface and thereby influences the ice velocity field~\cite{Schoof05,rignot2011ice}. However, the basal friction coefficient depends on conditions at the ice--bed interface that are not directly accessible to measurement. It is therefore inferred by combining observations of surface ice velocity with a mathematical model of ice flow. Satellite-derived velocity measurements provide extensive spatial coverage and enable the reconstruction of the basal friction field through the solution of an inverse problem constrained by partial differential equations (PDEs)~\cite{MorlighemRignotSeroussiEtAl10,PetraZhuStadlerEtAl12,IsaacPetraStadlerEtAl15}.

The resulting inverse problem is large-scale, nonlinear, and ill-posed. A common approach is to formulate it as a regularized nonlinear least-squares optimization problem and solve it using an inexact Newton--Krylov method. By exploiting Hessian information, Newton methods can achieve rapid local convergence under suitable assumptions, even for poorly conditioned problems~\cite{NocedalWright06, DemboEisenstat82}. At each Newton iteration, the dominant computational cost is the solution of a linear system involving the Hessian of the inverse problem objective. Although Hessian-vector products can be computed without explicitly forming the Hessian, each product requires expensive linearized forward and adjoint ice flow simulations. Consequently, the overall computational cost is primarily determined by the number of Krylov iterations required to solve the Newton systems~\cite{PetraZhuStadlerEtAl12,IsaacPetraStadlerEtAl15,GhattasWillcox21}. 
This motivates the development of Hessian preconditioners for use within the Krylov method to reduce the number of Krylov iterations.

This work develops a novel Laguerre--Gaussian point spread function (LGPSF) Hessian preconditioning method which exploits spatial localization in the Hessian of the data-misfit term of the least-squares optimization objective. 
The LGPSF Hessian preconditioner is high-rank, scalable with respect to mesh refinement and domain area, and robust to basal friction fields with high contrast and rapid spatial variation. 
Using the LGPSF preconditioner within the Krylov solves yields fast inversion in a small number of Krylov iterations. Fine mesh continental scale ice sheet inverse problems with strict convergence tolerances, which are 
prohibitively 
expensive for conventional regularization preconditioning, can now be solved with the LGPSF method at modest cost. 
While we focus on ice sheet inverse problems in this paper, the core of the proposed LGPSF method can be used for any inverse problem with highly informative data and local sensitivity of observations to parameter perturbations. 

\noindent{\it Related work.}
The estimation of basal friction from surface velocity observations has a long history in ice-sheet modeling. Early work used adjoint-based optimization methods, referred to as control methods, to estimate basal resistance by minimizing the discrepancy between observed and modeled ice velocities~\cite{MacAyeal93,JoughinMacAyealTulaczyk04}. Subsequent developments extended these approaches to higher-order and full-Stokes ice-flow models and to regional and continental-scale inversions~\cite{MorlighemRignotSeroussiEtAl10,PetraZhuStadlerEtAl12,MorlighemSeroussiLarourEtAl13}. Adjoint methods enabled efficient computation of gradients with respect to spatially distributed basal parameters, while inexact Newton--Krylov methods incorporated Hessian information through matrix-free Hessian-vector products. In particular,~\cite{IsaacPetraStadlerEtAl15} demonstrated scalable inversion of basal friction for a nonlinear full-Stokes model of the Antarctic ice sheet, using the regularization operator as a computationally inexpensive Hessian preconditioner.

Despite these advances, efficient solution of the Newton linear systems remains challenging when the regularization-preconditioned data-misfit Hessian has a large number of significant eigenvalues. For inverse problems with a compact regularization-preconditioned data-misfit Hessian, regularization-based preconditioning can yield mesh-independent Krylov convergence~\cite{GhattasWillcox21}. Early work by Flath et al.~\cite{FlathEtAl11} exploited global low-rank approximations to capture the dominant data-misfit contribution to the Hessian, and such approximations have been used in large-scale ice-sheet inverse problems~\cite{IsaacPetraStadlerEtAl15}. However, conventional matrix-free low-rank constructions require a number of Hessian-vector products that grows with the retained rank~\cite{HalkoMartinssonTropp11}. The rank grows with the ice sheet area, which means that low-rank methods are extremely expensive in large-scale problems, even when the rank is independent of mesh refinement.
More generally, the number of significant Hessian modes grows with more informative observations and weaker regularization, so highly informative data means large ranks and therefore large computational costs~\cite{Alger19}.
This limitation has motivated Hessian approximation methods that exploit structure beyond global low rank. Hierarchical matrix approximations have been investigated for PDE-constrained inverse problems~\cite{AmbartsumyanEtAl20}, including hierarchical off-diagonal low-rank approximations for ice-sheet model initialization~\cite{HartlandStadlerPeregoEtAl23}. Their construction from matrix-free Hessian actions, however, can still require many expensive PDE solves. Our previous work~\cite{AlgerHartlandPetraEtAl24} introduced an impulse response interpolation point spread function approach that exploits spatial localization of Hessian impulse responses to construct high-rank Hessian approximations using a small number of operator applications. In particular, we identified regimes in which increasing Hessian rank is accompanied by more localized impulse responses, making the approach attractive precisely when global low-rank approximation becomes expensive. The resulting preconditioners substantially reduced the number of PDE solves required for a synthetic Stokes ice-flow inverse problem. However, extending this approach to realistic continental-scale ice-sheet models presents significant challenges. High contrasts and rapid spatial variation in the basal friction field yield Hessian impulse responses that change rapidly and sometimes contain significant negative components, both of which limit the efficiency and robustness of our previous method. 
These challenges motivate the LGPSF method we present in this paper, which captures rapid impulse response variations, is robust to negative kernel values, and only requires a small number of expensive Hessian-vector products.

\noindent{\it Contributions.}

(i) We introduce a Laguerre--Gaussian point spread function  method for approximating the data-misfit Gauss--Newton Hessian (see Section~\ref{sec:hessian_approximation}). Unlike our earlier point spread function (PSF) method~\cite{AlgerHartlandPetraEtAl24}, which interpolates impulse responses computed at selected points, LGPSF fits each impulse response separately using Laguerre--Gaussian (LG) modes in local ellipsoid coordinates. Gaussian decay provides spatial localization, while the ellipsoid parameters and higher-order modes capture variation in the scale, anisotropy, and shape of the responses. The fits are computed through ``row probing:'' small, independent least-squares problems using Hessian-vector products with random vectors as training data. For a fixed number of LG model parameters per impulse response, the required number of random vectors is independent of the global Hessian rank.

(ii) We develop a computational framework for constructing and applying the resulting Hessian preconditioner (see Sections~\ref{sec:hessian_approximation} and~\ref{sec:downstreamops}). This includes a screened Poisson surrogate for initializing the ellipsoids, adaptive fitting and probing, and sparse assembly with weighted symmetrization. A global low-rank representation is then constructed using the sparse approximation, requiring no additional linearized Stokes solves. We also describe preconditioner reuse across Newton iterations and parallel implementation.

(iii) We demonstrate the method on inversion for basal friction beneath the Antarctic ice sheet using surface velocity observations and a nonlinear full-Stokes model with approximately 1.2 million basal parameters (see Section~\ref{sec:numerical_results}). LGPSF preconditioning clusters the Hessian spectrum and enables fast convergence to low tolerances. The problems we solve and tolerances we achieve are intractable for existing approaches within reasonable computational budgets.
Additional experiments assess approximation accuracy under mesh refinement, decreasing regularization, and increasing domain area.

\section{Background}
\label{sec:background}

\subsection{Forward ice-sheet model}
\label{sec:forward}

We model ice as a viscous, shear-thinning, incompressible fluid governed by the nonlinear Stokes equations~\cite{Hutter83,Paterson94}. The formulation follows our previous work~\cite{IsaacPetraStadlerEtAl15,IsaacStadlerGhattas15}, with modifications reflecting the current continental-scale model implementation. Let $\Omega\subset\R^3$ denote the ice domain, whose boundary is decomposed as 
$\partial\Omega
    =\Gammat\cup\Gammab
     \cup\Gammag\cup\Gammaf
     $.
Here $\Gammat$ and $\Gammab$ denote the upper and basal surfaces, respectively. The lateral boundary is partitioned into $\Gammag$, adjacent to grounded ice, and $\Gammaf$, adjacent to floating ice. For a basal friction parameter field $\beta$, the state variables are the ice velocity $\uu$ and the dynamic pressure $p$, determined~by
\begin{subequations}
\label{eq:forward}
\begin{align}
-\gbf{\nabla}\cdot\gbf{\sigma}(\uu,p)
&=\gbf f
&&\text{in }\Omega,
\label{eq:momentum}\\
\gbf{\nabla}\cdot\uu&=0
&&\text{in }\Omega,
\label{eq:mass}\\
\gbf{\sigma}\gbf n&=\gbf 0
&&\text{on }\Gammat\cup\Gammag\cup\Gammaf,
\label{eq:traction_bc}\\
\uu\cdot\gbf n&=0
&&\text{on }\Gammab,
\label{eq:normal_bc}\\
\gbf P\gbf{\sigma}\gbf n+\beta\,\gbf P\uu&=\gbf 0
&&\text{on }\Gammab.
\label{eq:sliding_bc}
\end{align}
\end{subequations}
Here $\gbf{\sigma}(\uu,p)$ is the dynamic stress tensor, decomposed into isotropic and deviatoric components as
\begin{equation}
\label{eq:dynamic_stress}
\gbf{\sigma}(\uu,p)
= \eta(\uu)\edot(\uu)-p \Iitalic,
\end{equation}
where $-p \Iitalic$ is the isotropic pressure contribution, and $\eta(\uu)\edot(\uu)$ is the deviatoric stress. The deviatoric stress is related to the strain rate $\edot(\uu)=\frac12\left(\gbf{\nabla}\uu+\gbf{\nabla}\uu^T\right)$ through a nonlinear constitutive law with effective viscosity $\eta$ specified by Glen's flow law below; see, e.g.,~\cite{Hutter83,IsaacStadlerGhattas15}. The right-hand side $\gbf f$ represents the gravitational body force after accounting for the hydrostatic pressure contribution; its precise definition is given in Appendix~\ref{sec:appendixA}.

In the boundary conditions, $\gbf n$ denotes the outward unit normal, and $\gbf P=\gbf I-\gbf n\gbf n^T$ denotes the projection onto the local tangential plane. The Robin boundary condition~\eqref{eq:sliding_bc} relates the tangential basal traction to the tangential ice velocity through the basal friction coefficient $\beta$, thereby modeling resistance to basal sliding. The basal friction coefficient is parameterized in terms of the
dimensionless basal parameter $m=m(\bs x)$ as
\label{eq:beta_parameterization}
    $\beta=\beta_0\exp(m)$,
where $\beta_0$ is a fixed reference friction coefficient. Ice rheology is described by a regularized Glen flow law~\cite{Glen1955},
\begin{equation}
\label{eq:glenslaw}
\eta(\uu)
=
A(\Tstar)^{-1/n}
\left(
\secinve+\epsvisc
\right)^{\frac{1-n}{2n}},
\qquad
\secinve=\frac12\edot(\uu):\edot(\uu),
\end{equation}
where $n=3$ is the Glen exponent, and $\epsvisc > 0$ regularizes the viscosity at small strain rates. The rate factor $A$ depends on the pressure-adjusted temperature $\Tstar$ according to the Paterson--Budd relation~\cite{PatersonBudd82}. Details of this relation, the construction of the prescribed temperature field, and the values of the physical constants and model parameters are provided in Appendix~\ref{sec:appendixA}.

\paragraph{Parallel discretization}
We discretize the nonlinear Stokes problem on a hexahedral mesh using the stable mixed finite element pair $\mathcal{Q}_2\times\mathcal{Q}^{\rm disc}_0$, consisting of continuous tensor-product quadratic finite elements for each component of the velocity and discontinuous piecewise constants for the pressure~\cite{HeuvelineSchieweck07,ToselliSchwab03,IsaacStadlerGhattas15}. The basal parameter $m$ is discretized using continuous $\mathcal{Q}_2$ finite elements on the basal surface~$\Gammab$. The distributed-memory parallel discretization is implemented using \texttt{p4est} \cite{burstedde2011p4est}. The domain is partitioned by a Morton space-filling curve ordering and the 2D basal mesh inherits its partitioning from the 3D mesh.

\paragraph{Scalable solution of the Stokes system}
The nonlinear discrete Stokes equations are solved using an inexact Newton--Krylov method~\cite{IsaacStadlerGhattas15}. At each Newton iteration, the resulting linearized Stokes system is solved iteratively using a Krylov method equipped with a scalable block triangular preconditioner. Algebraic multigrid
provides mesh-independent treatment of the elliptic velocity block, and a diagonal inverse viscosity weighted lumped mass matrix is used for the Schur block.
The scalability of this method has been studied in~\cite{IsaacStadlerGhattas15}.

\subsection{Deterministic inverse problem}
\label{sec:det_inverse}

We infer the basal friction parameter $m$ from observations of the ice-surface velocity $\uu^{\rm obs}$ on $\Gammat$. The deterministic inverse problem is formulated as the regularized nonlinear least-squares problem
\begin{equation}
\label{eq:det_invers_gen}
\min_m \Jinf(m)
:=
\Jmisinf\big(\uu(m)\big)
+\Jreginf(m),
\end{equation}
where $\uu(m)$ is obtained by solving the nonlinear Stokes problem with given $\minf$. The data-misfit functional is
\begin{equation}
\label{eq:det_inverse}
\Jmisinf(\uu)
=
\frac12
\int_{\Gammat'}
W 
\left|
\uu-\uobs
\right|^2
\dd s,
\qquad
W=
\frac{1}{|\uobs|^2+\epsmis},
\end{equation}
where $\uobs$ is the observed surface velocity data,
$\Gammat' \subset \Gammat$ denotes top surface region where observations are available, 
and the weighting $W$ comes from a multiplicative noise model, and $\epsmis$ guards against weight blowup in slow flow regions. Details about the observation data source, how it is processed to obtain $\uobs$ and $\Gammat'$, and the choice of parameter $\epsmis$ are given in the numerical results setup (see Section~\ref{sec:numerical_results}). With our choice of $\epsmis$, ice flowing faster than roughly $1\,\text{km/yr}$ uses multiplicative weighting, and slower ice uses uniform weighting.

We employ an $H^1$-type regularization of the basal parameter,
\begin{equation}
\label{eq:regcost}
\Jreginf(m)
=
\frac{\regparam}{2}
\int_{\Gammab}
\left(
|\nabla_{\Gamma}m|^2+\epsreg m^2
\right)\dd s,
\end{equation}
where $\nabla_{\Gamma}$ denotes the surface gradient on $\Gammab$, $\regparam>0$ is the regularization parameter, and $\epsreg>0$ is a small shift that controls the constant mode and renders the regularization operator positive definite. The first term penalizes spatial variations in the inferred basal parameter, while the second provides a small penalty on its magnitude. The corresponding natural boundary condition is $\nabla_{\Gamma}m\cdot\boldsymbol{\nu}=0$ on $\partial\Gammab$, where $\boldsymbol{\nu}$ denotes the outward conormal to $\partial\Gammab$ within the basal surface.

\subsection{Matrix-free Newton--Krylov optimization}
\label{sec:newton_krylov}

We solve the deterministic inverse problem~\eqref{eq:det_invers_gen} using the standard inexact, matrix-free Newton--Krylov method with line-search globalization~\cite{NocedalWright06}.
At iteration $k$, the search direction $\minfhat_k$ is computed approximately from
\begin{equation}
\label{eq:newton_system}
    \mathcal{H}(m_k) \minfhat_k=-\mathcal{G}(m_k),
\end{equation}
where $\Ginf(m_k)$ is the gradient of the inverse problem objective, and $\Hinf$ denotes either the full Newton Hessian, $\frac{d^2\mathcal{J}}{dm^2}$, or the Gauss--Newton approximation. The parameter is updated as
\begin{equation}
    m_{k+1}=m_k+\alpha_k \minfhat_k,
\end{equation}
where $\alpha_k$ is determined by a backtracking Armijo line search.

Derivatives of the objective are computed using adjoint calculus; see, e.g.,~\cite{PetraZhuStadlerEtAl12,IsaacPetraStadlerEtAl15}. The Hessian decomposes into data-misfit and regularization contributions, i.e.,
\begin{equation}
\label{eq:hessian_decomposition}
    \mathcal{H}(m)
    =
    \Hmisinf(m)
    +
    \Hreginf,
\end{equation}
where $\Hreginf$ denotes the Hessian of the regularization functional $\Jreginf$ defined in~\eqref{eq:regcost}, including the regularization parameter $\gamma$. We note that neither the Hessian nor its components are formed explicitly. Instead, Hessian-vector products are computed matrix-free using incremental forward and adjoint (linear) Stokes solves~\cite{GhattasWillcox21,PetraSachs21}.
The gradient requires one adjoint Stokes solve in addition to the nonlinear forward solve, while each Hessian-vector product requires one incremental forward and one incremental adjoint Stokes solve. We refer to~\cite{PetraZhuStadlerEtAl12,IsaacPetraStadlerEtAl15} for the derivation of the corresponding adjoint and incremental equations for ice sheet inverse problems.

The Newton system~\eqref{eq:newton_system} is solved inexactly using truncated preconditioned conjugate gradients with a symmetric positive definite preconditioner,
with early termination determined by the classical superlinear Eisenstat-Walker condition $|\mathcal{H}_k \minfhat_k+\mathcal{G}(m_k)| \le \min(0.5, (|\mathcal{G}(m_k)|/|\mathcal{G}(m_0)|)^{0.5})|\mathcal{G}(m_k)|$. The iteration is also truncated early if negative curvature is encountered. 
We use the Gauss-Newton approximation of the Hessian (see, e.g., \cite{NocedalWright06}) during the initial Newton iterations, then permanently switch to the full Newton Hessian once the gradient norm drops below its initial value by a factor of $10$. For simplicity of notation, we use the same symbols (e.g., $\mathcal{H}$, $\Hmisinf$) to refer to both the full and Gauss-Newton Hessians, with the distinction understood from the context. 

Our LGPSF framework (Section~\ref{sec:hessian_approximation}) builds an approximation of $\Hmisinf$, which is combined with $\Hreginf$ to construct an approximation of $\mathcal{H}$. Solves with the resulting LGPSF approximation of $\mathcal{H}$ are used to precondition the Newton system. In order to encourage positive definiteness of the preconditioner, the LGPSF misfit Hessian approximation is always built from the Gauss-Newton misfit Hessian. The classical baseline we compare our preconditioner to is regularization preconditioning: the Hessian is approximated by $\Hreginf$, and inexpensive solves with $\Hreginf$ are used to precondition the Newton system. Regularization preconditioning has been used previously in large-scale ice-sheet inverse problems~\cite{IsaacPetraStadlerEtAl15}. However, as we demonstrate in our numerical results, regularization preconditioning alone fails to include important information in $\Hmisinf$, leading to large numbers of Krylov iterations and hence expensive Krylov solves.

\subsection{Hessian kernel and impulse responses}
\label{sec:kernel_impulse}

Let $\Phi: \Gammab \times \Gammab \rightarrow \mathbb{R}$ denote the integral kernel for the Gauss-Newton Hessian:
\begin{equation}
	(\HGNmisinf u)v = \int_{\Gammab} \int_{\Gammab} v(y) \Phi(y,x) u(x) \mathrm{d}x \mathrm{d}y.
\end{equation}
We note that in the numerical sections, $\Gammab$ is the flattened two-dimensional version of the original $\Gammab$. Further, let 
\begin{equation*}
	\phi_x = (\HGNmisinf \delta_x^*)^* = \Phi(~\cdot~,x)
\end{equation*}
denote the impulse response of $\HGNmisinf$ to a point source at location $x$. Here $\HGNmisinf \delta_x^*$ formally denotes application of $\HGNmisinf$ to a point source at location $x$ (defined weakly), and $(\HGNmisinf \delta_x^*)^*$ is the Riesz representative of $\HGNmisinf \delta_x^*$. Intuitively, the quantity $\Phi(~\cdot~,x)$ can be thought of like a ``column'' (or, by symmetry, ``row'') of the bilinear function $\Phi$. This intuition is exact under discretization of $\Phi$ by a kernel matrix $\boldsymbol{\Phi}$; in this case the columns (or rows) of $\boldsymbol{\Phi}$ are discrete representations of the impulse responses, as discussed below in the discretization paragraph. For more details on impulse responses, see~\cite[Sections 3.1 and 3.3]{AlgerHartlandPetraEtAl24}.

\runinheading{Locality} The Gauss-Newton Hessian is local, in the sense that $\phi_x$ is supported near $x$. Let $\Finf$ denote the Jacobian of the mapping from basal parameter to surface observations, and let $\Winf$ denote the operator that performs pointwise multiplication with the weighting function $W$. Intuitively, if you perturb the basal friction field at $x$, it will affect the velocities on the surface in a local region above $x$ ($\Finf$ is local). Imagine putting a boulder under the ice in east Antarctica: this change will have negligible impact on the surface ice velocity in west Antarctica. Likewise, surface perturbations in the model velocity residual only affect the gradient of the optimization problem in a local region below the perturbation ($\FTinf$ is local). The operator $\Winf$ is local because it is a multiplication (diagonal) operator. The Gauss-Newton Hessian, which takes the form $\FTinf \Winf \Finf$, is local because it is the composition of these local operations. A gallery of impulse responses (the function that results from applying the Hessian to a point source), illustrating locality, is shown in the right column of Figure~\ref{fig:gallery}.

\runinheading{Discretization} At the discrete level, the misfit Gauss-Newton Hessian $\HGNmisdisc$ and kernel $\Phidisc$ are related by
\begin{equation*}
\HGNmisdisc = \Mdisc \Phidisc \Mdisc,
\end{equation*}
where $\Mdisc$ denotes the mass matrix. We note that throughout the paper we use the lumped mass matrix, which is a diagonal approximation to the $L^2(\Gammab)$ inner product. We recommend always using lumped mass matrices to build and use our Hessian approximations, even if consistent mass matrices are used elsewhere. This simplifies the implementation considerably and has little impact on the Hessian approximation accuracy. 

The $k$th row $\boldsymbol{\phi}_k^T$ of $\Phidisc$ is the discrete impulse response of $\HGNmisdisc$ to a point source at the $k$th degree of freedom location $x_k$. Note that we do not have access to matrix entries of $\HGNmisdisc$ and $\Phidisc$; we can only glean information about these matrices by applying $\HGNmisdisc$ to vectors, $\xivec \mapsto \HGNmisdisc \xivec$, and each matrix-vector product requires solving linearized Stokes PDEs. 
Matrix-vector products $\boldsymbol{\omega} \mapsto \Phidisc \boldsymbol{\omega}$ are done via the formula 
$$
\Phidisc \boldsymbol{\omega}=\Mdiscinv (\HGNmisdisc (\Mdiscinv \boldsymbol{\omega})),
$$ 
which requires one application of $\HGNmisdisc$ to a vector and two cheap lumped mass matrix solves.

\section{LGPSF Hessian approximation}
\label{sec:hessian_approximation}
In this section, we describe our Laguerre-Gaussian point spread function (LGPSF) Hessian approximation method. The idea of the method is to model each row of the Hessian (i.e., each mass-weighted impulse response) as a weighted linear combination of locally supported basis functions. Although the impulse responses are local, their size and anisotropy vary dramatically over the domain. We therefore model each impulse response independently. The support of each impulse response is modeled as an ellipsoid, and the impulse response itself is modeled as a linear combination of Laguerre-Gaussian (LG) basis functions scaled to that ellipsoid's size and shape (Section~\ref{sec:LG_model}). The ellipsoid shape parameters and LG basis function coefficients are fit to probing data which is generated adaptively by applying the Hessian to random vectors (Sections \ref{sec:row_probing} and \ref{sec:single_row_fitting}). The required number of probing vectors is modest, and scales with the complexity of the individual impulse responses rather than the global Hessian rank.

Before the fitting, a-priori initial guesses for the impulse response support ellipsoids are constructed by applying moment probing to a cheap screened Poisson Hessian surrogate (Section \ref{sec:apriori_ellipsoid_estimation}). After the fitting, the fitted model is assembled into a sparse matrix, and the regularization preconditioned version of this sparse matrix is converted to global low-rank (GLR) format (Section~\ref{sec:assembly_and_glr}) for downstream use (Section~\ref{sec:downstreamops}). The conversion to GLR format uses the sparse approximation in place of the misfit Hessian, and hence does not require expensive Stokes solves.
The primary downstream use in this paper is preconditioning Newton-Krylov methods for solving the deterministic ice sheet inverse problem. In Section~\ref{sec:ski_rental} we describe a simple ``ski-rental economics'' strategy for deciding when to rebuild the preconditioner versus when to re-use the preconditioner built in a previous Newton iteration. 
Our large-scale distributed-memory parallel implementation of the method is described in Section~\ref{sec:parallel_implementation}.

\subsection{Laguerre-Gaussian (LG) impulse response model}
\label{sec:LG_model}

\begin{figure}[t!]
    \centering
    \input{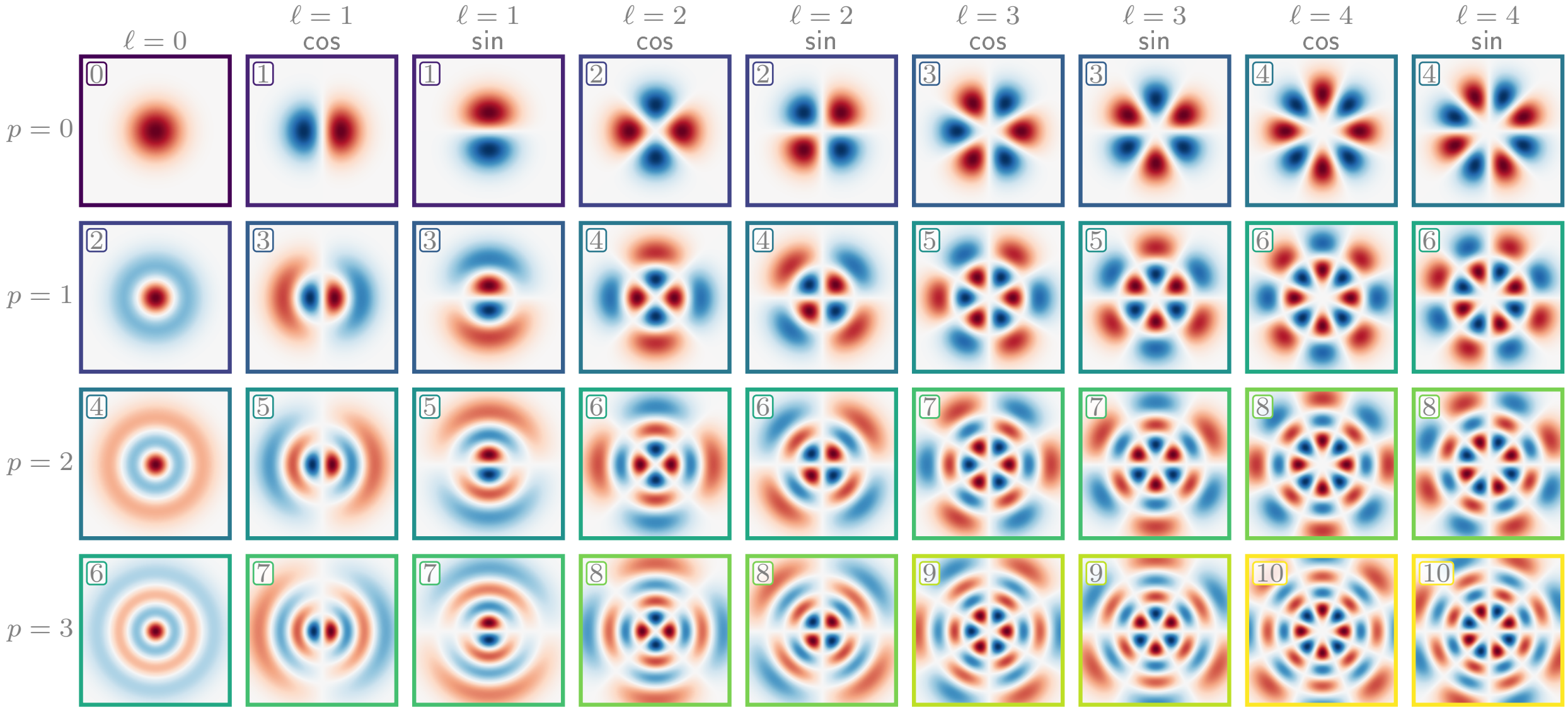}
    \caption{
    LG modes with radial index $p$ and angular index $\ell$. Modes are included in the fit in increasingly larger ``wedges'' of the form $2\lgorderindex+\lgangleindex \le \lglevel$ for $\lglevel=0,1,2,\dots$. The level $\lglevel$ for each mode is shown in the top left of its plot. Note that the table is truncated at $p\le 3$ and $\ell \le 4$ for display, hence some modes for levels $\lglevel \ge 5$ are not shown.
    }
    \label{fig:lg_modes}
\end{figure}

Recall the Gauss-Newton misfit Hessian $\HGNmisinf$ from Sections~\ref{sec:newton_krylov}~and~\ref{sec:kernel_impulse}, which is available only through matrix-vector products, and has kernel $\Phi$ and impulse responses $\phi_x$.
As in~\cite[Section 4.1]{AlgerHartlandPetraEtAl24}, we model the support of $\phi_x$ with an ellipsoid
\begin{equation}
\label{eq:support_ellipsoid}
E_x := \{x' \in \Gammab: (x' - \mu(x))^T \Sigma(x)^{-1} (x' - \mu(x)) \le \tau^2\},
\end{equation}
where $\mu:\Gammab \rightarrow \mathbb{R}^d$ is a spatially varying mean, $\Sigma:\Gammab \rightarrow \mathbb{R}^{d \times d}$ is a spatially varying covariance 
for spatial dimension $d$. For the ice sheet Hessian the domain in question is the flattened basal surface, therefore $d=2$. The method we present in this paper (and the corresponding implementation) is dimension-agnostic.
The scalar $\tau$ determines the ellipsoid scaling, and $E_x$ is the set of points within $\tau$ standard deviations of $\mu(x)$ for the Gaussian distribution with mean $\mu(x)$ and covariance $\Sigma(x)$. In our implementation, we use $\tau=4$, corresponding to a ``$4\sigma$'' ellipsoid, where $\sigma^2$ are the eigenvalues of $\Sigma$. At this point, the moments $\mu$ and $\Sigma$, and hence the ellipsoids $E_x$ are not known;  estimating the ellipsoids from Hessian applies is one of the central goals of the Hessian approximation procedure.

We model $\phi_x$ as a linear combination of Laguerre-Gaussian basis functions (LG modes) in local ellipsoid coordinates:
\begin{equation*}
    \phi_x(y) \approx \sum_{i \in S} c_{i}(x)\psi_{i}(\Sigma(x)^{-1/2}(y-\mu(x))),
\end{equation*}
where $\{\psi_{i}\}_{i \in S}$ are a chosen set of LG modes, which are defined as $L^2$-orthonormal eigenfunctions of the isotropic harmonic oscillator $-\Delta_x+|x|^2$. Let $Y_{\lgangleindex,\lgbasisindex}$ denote spherical harmonics~\cite{stein-weiss,efthimiou}, and let $L_\lgorderindex^{(\alpha)}$ denote generalized Laguerre polynomials \cite[\S18.9]{dlmf}. Here, the index $\lgorderindex \ge 0$ is the degree of the Laguerre polynomial, $\lgangleindex \ge 0$ is the angular degree of the spherical harmonic, and $\lgbasisindex$ indexes an orthonormal basis of the spherical harmonics of degree $\lgangleindex$.~\footnote{These index names are also used elsewhere in the paper to denote
other quantities: $p$ for pressure, $\ell$ for the membrane lengthscale, and $m$ for the basal parameter.} Writing index $i$ as the triple $i=(\lgorderindex,\lgangleindex,\lgbasisindex)$, LG modes $\psi_i=\psi_{\lgorderindex,\lgangleindex,\lgbasisindex}$ are given by
\begin{equation*}
\psi_{\lgorderindex,\lgangleindex,\lgbasisindex}(u) = 
\left(\frac{2\,\lgorderindex!}{\Gamma(\lgorderindex+\alpha+1)}\right)^{\frac{1}{2}}
|u|^{\lgangleindex} 
Y_{\lgangleindex,\lgbasisindex}\!\left(\frac{u}{|u|}\right)
L_\lgorderindex^{(\alpha)}(|u|^2)
e^{-|u|^2/2}.
\end{equation*}
Here, $\alpha=\lgangleindex+d/2-1$.
Figure~\ref{fig:lg_modes} illustrates LG modes.

At the discrete level, we model $\boldsymbol{\phi}_k \approx \widetilde{\boldsymbol{\phi}}_k(\cvec, \thetavec)$, 
\begin{equation*}
\left(\widetilde{\boldsymbol{\phi}}_k(\cvec, \thetavec)\right)_l = \sum_{i \in S} c_i\psi_{i}(\Ldisc(\thetavec)^{-1}(x_l-\mu)) + \cspike \boldsymbol{\delta}_{kl},
\end{equation*}
for all degree of freedom locations $x_l$ of the discretization.
Here, $\mu$ is the ellipsoid center, $\Ldisc(\thetavec)$ is a square root of the ellipsoid covariance, $\boldsymbol{\Sigma}=\Ldisc(\thetavec)\Ldisc(\thetavec)^T$, parameterized in log-Cholesky format, $\thetavec=(\log \logcholparam_{11},\dots,\log \logcholparam_{dd}, \logcholparam_{21}, \logcholparam_{31}, \logcholparam_{32}, \dots)$, a format which is amenable to optimization over the space of Cholesky factors~\cite{pinheiro1996unconstrained}. Diagonal entries are encoded logarithmically and the off-diagonal entries are encoded directly. The set $S$ indexes ``active'' LG modes used in the approximation. The term $\cspike \mathbf{\delta}_k$ is a scaled one-hot vector with nonzero unit at position $k$, which is used to increase robustness of the approximation in under-meshed regions where the discrete impulse response looks like a spike. 

Each $\boldsymbol{\phi}_k$ is approximated using different $S$, $\cvec$, $\mu$, and $\thetavec$.
The mean $\mu$ is fixed within each fit, while
$S$, $\cvec$, and $\thetavec$ are fitted using information gleaned from Hessian-vector products.
Different fits use either an a-priori center based on a surrogate, $\muapriori$, or the point-source location, $x_k$.
The method in Section~\ref{sec:apriori_ellipsoid_estimation}
provides $\muapriori$ and the a priori surrogate covariance
$\Sigmaapriori$, which is used to initialize $\thetavec$.
We found that fixing $\mu$ yields more robust fits than
also optimizing for $\mu$.
The problem with the alternative (including $\mu$ as a fit variable) is that the effective center of the fitted function can be shifted either by changing $\mu$, or by changing the coefficients $\cvec$, and this ambiguity yields a substantially more ill-conditioned optimization landscape.

\subsection{Row probing}
\label{sec:row_probing}

In matrix probing~\cite{chiu2012matrix,demanet2012matrix}, the Hessian or its inverse is modeled as a linear combination of known operators weighted by unknown coefficients. The Hessian is probed with random vectors, then a least squares problem is solved to fit the coefficients so that the action of the Hessian model on the probes matches the action of the true Hessian on the probes. Here, we also probe the Hessian with random vectors to generate data. But instead of fitting the entire Hessian as a unit, we fit each row separately.

We apply $\boldsymbol{\Phi}$ to $\nprobe$ random probing vectors $\boldsymbol{\omega}^{(j)}$:
\begin{equation*}
\yvec^{(j)} = \Phidisc \omegavec^{(j)} = \Mdiscinv \HGNmisdisc \Mdiscinv \omegavec^{(j)}, \qquad j=1,\dots,\nprobe.
\end{equation*}
Deterministic hashed Gaussian probes are drawn from the isotropic normal distribution in the $\Mdiscinv$-weighted space, i.e., $\omegavec^{(j)} = \Mdisc^{1/2} \xivec^{(j)}$, where $\xivec^{(j)}$ is a white noise vector.
Since each component of the result reads $y_k^{(j)} = \boldsymbol{\phi}_k^T \omegavec^{(j)}$,
each Hessian-vector product obtains independent information about each discrete impulse response $\boldsymbol{\phi}_k$. We fit each discrete impulse response (each row of $\Phidisc$) to the probing data by solving the following nonlinear least squares problems:
\begin{equation}
\label{eq:LG_fit_problem}
    \min_{\cvec, \thetavec}~\sum_{j=1}^{\nprobe} \frac{1}{2}\left(y_k^{(j)} - \widetilde{\boldsymbol{\phi}}_{k}(\cvec, \thetavec)^T \omegavec^{(j)}\right)^2, \quad k = 1, \dots, N,
\end{equation}
one fit for each Hessian row $k$.
Note that these optimization problems are small and independent. They are solved in embarrassingly parallel manner using the fitting method described in Section \ref{sec:single_row_fitting}.
After determining optimal parameters $\cvec_k^*, \thetavec_k^*$ for each row $k$, the fitted discrete impulses $\widetilde{\boldsymbol{\phi}}_k^* = \widetilde{\boldsymbol{\phi}}_k(\cvec_k^*, \thetavec_k^*)$ form the rows of a kernel approximation, which is converted to a Hessian approximation via methods described in Section \ref{sec:assembly_and_glr}.

Finally, here the use of a lumped mass matrix also has little impact on the accuracy of the row-by-row fitting procedure. This is because the row-by-row fitting process does not depend on the row scalings, and is only sensitive to the column scalings if the mesh density varies significantly over the local impulse response length scale; variations in mesh density over longer length scales do not affect the local row fits. 

\runinheading{Required number of probes} 
Conventional low-rank approximation methods require $\nprobe$ to be proportional to the Hessian rank, which depends on the informativeness of the data in the inverse problem. 
In contrast, row probing requires $\nprobe$ to be proportional to the number of LG modes used to fit each impulse response. Highly localized impulse responses (small ellipsoids: large operator rank) and large variations in impulse response shape over the domain (highly varying ellipsoids: large symbol rank) greatly increase the number of probes needed for low-rank and matrix probing methods, but have no effect on the number of probes required for row probing.

\runinheading{Loose solver tolerances for probes} Since probes are merely used to build a preconditioner, incremental Stokes solves performed during Hessian probing may be solved to a looser tolerance than incremental Stokes solves in other parts of the Newton-CG algorithm. In our implementation, probes use an incremental Stokes solve relative tolerance of $10^{-4}$, while all other incremental Stokes solves are performed to relative tolerances of $10^{-10}$ or $10^{-11}$. Hence, Hessian applies for probing are cheaper than Hessian applies for CG iterations (in our implementation, roughly $8\times$ cheaper).

\subsection{Single row fitting method}
\label{sec:single_row_fitting}

The optimization problem \eqref{eq:LG_fit_problem} is solved by VarPro~(Section \ref{sec:varpro}) on a reduced set of degrees of freedom in a region (``window'') surrounding the row center point (Section~\ref{sec:windows_and_coarsening}). Fits are repeated on a sequence of LG mode sets (Section~\ref{sec:adaptive_LG_selection}) for several initial guesses $\thetavec_0$ (Section~\ref{sec:row_probe_initial_guess}), and the best fit is selected based on cross-validation. 
The ellipsoid covariance, in log-Cholesky parameterization, is one of the unknowns we are optimizing for. However, several components of our optimization method require a rough a-priori estimate of this covariance, which must be provided before the optimization begins. We present a method for constructing the a-priori covariance estimate in Section \ref{sec:apriori_ellipsoid_estimation}.

\subsubsection{Windows and coarsening}
\label{sec:windows_and_coarsening}

\begin{figure}[t!]
    \centering
    \input{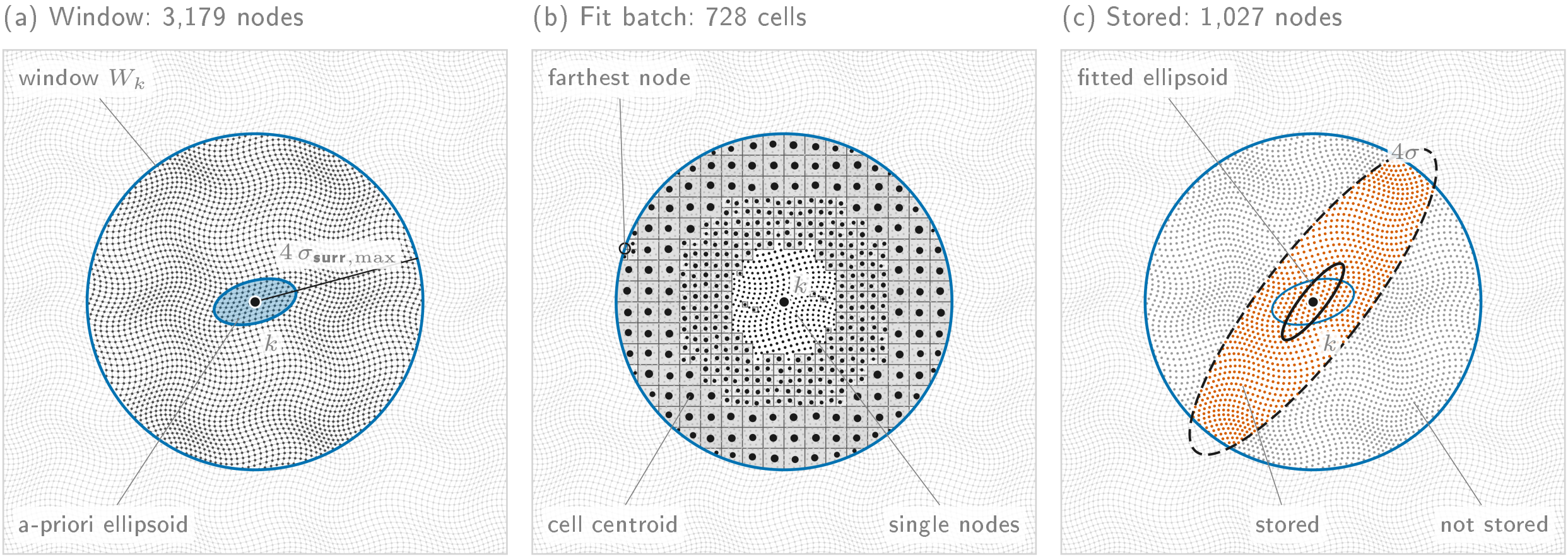}
    \caption{Cartoon illustration of the window used for one row fit. Left: Un-coarsened window. Points indicate degree of freedom locations. The small ellipsoid is the $1\sigma$ a-priori ellipsoid, and the large circle is the isotropic window disk. Center: Coarsened window. Points near the window center remain unchanged, while points farther away are replaced by mass-weighted centroids in graded quadtree boxes. Right: nonzero entries of the unsymmetrized sparse row correspond to points (red) in the intersection of the $4\sigma$ fitted ellipsoid (black dashed ellipsoid) with the window (see Section~\ref{sec:sparse_assembly}).
    }
    \label{fig:window_support}
\end{figure}

In principle, each row fit could be performed using points and mass weights for all degrees of freedom in the entire domain. However, this is wasteful because $\widetilde{\boldsymbol{\phi}}_{k}(\cvec, \thetavec)$ is negligibly small outside of a local region surrounding $x_k$. We therefore restrict the optimization problem for row $k$ to a subset of degrees of freedom in a small region around $x_k$, which we call the fit ``window''. 
Choosing a smaller window incurs more fitting error, while choosing a larger window increases fitting costs.
We use a ball-shaped window with radius $R=4 \sigma_\text{surr,max}$, where $\sigma_\text{surr,max}^2$ is the largest eigenvalue of the a-priori surrogate covariance (see Section~\ref{sec:apriori_ellipsoid_estimation}). 

Even though the windows are local, some windows still contain large numbers of points. For example, in our numerical experiments we found that some windows in fast flow coastal regions near the Ross ice shelf contained more than ten thousand points, which made the row fits expensive. To address this problem, we introduce window coarsening. For windows which contain large numbers of points, the window is partitioned into a graded mesh of dyadic boxes, and all points within each box are replaced by their mass weighted centroid (as illustrated in Figure~\ref{fig:window_support} (center)). The vector data $\omegavec$ and mass lumps are accumulated into the new boxes, and the LG modes are evaluated at the centroids. The row fit is performed using this ``coarsened'' data on the centroid points instead of the original data on the original points. This reduces the size of the fitting problem from the number of points in the window (which may be large) to the number of coarsened centroids (which can be controlled by adjusting the coarsening parameter). The approach is inspired by techniques used in Barnes-Hut simulation~\cite{barnes1986hierarchical}. 

The details of the graded mesh construction are as follows. Let the window be a ball in dimension~$d$ with radius~$R$, let $\epscoarsen$ denote the grading ratio, and consider a dyadic box with side length $s$ which is distance~$r$ from zero at the closest corner\footnote{Here $d=2$, but the algorithm and our implementation work in arbitrary dimension.}. The graded mesh of boxes is constructed by recursively subdividing $[-R,R]^d$ by factors of two in each dimension. Subdivision of a box stops when $r/s \ge \sqrt{d} / \epscoarsen$ (the box is small enough given its radius) or the box contains at most one point\footnote{In our implementation, the farthest node from the window center is also kept unchanged as a special case, so that the radius of the window points does not change with coarsening. This is a code convenience which allows the radius of the coarsened point cloud to be used safely in place of the window radius in some downstream operations.}. With this construction, doubling the radius roughly doubles the box size, and points within a few mesh spacings of the center are typically used in the row fit unchanged. The window and coarsening is illustrated in Figure~\ref{fig:window_support}. In our implementation, $\epscoarsen = 0.3$, and windows are coarsened if they contain more than 250 points.

\subsubsection{VarPro}
\label{sec:varpro}

To exploit the separable structure of the nonlinear least-squares
problem~\eqref{eq:LG_fit_problem}, in which the residual is linear
in $\cvec$ and nonlinear in $\thetavec$, we employ the variable
projection (VarPro) method
\cite{golub2003separable,golub1973differentiation}.
Writing the optimization problem as
\begin{equation}
\min_{\cvec, \thetavec}~f(\cvec, \thetavec),
\end{equation}
where $f$ is the objective function, VarPro determines the minimizer
$(\cvec^*(\thetavec^*),\thetavec^*)$ by solving
\begin{equation}
\thetavec^* = \arg\min_{\thetavec}
f(\cvec^*(\thetavec),\thetavec),
\qquad
\cvec^*(\thetavec) = \arg\min_{\cvec}
f(\cvec,\thetavec).
\end{equation}
The inner optimization problem for $\cvec^*(\thetavec)$ is a small
linear least-squares problem solved directly via QR factorization.
The outer nonlinear optimization problem for $\thetavec^*$ is
solved using the Levenberg--Marquardt method
\cite{more1977levenberg} with the Kaufman Jacobian approximation
\cite{kaufman1975variable}.

\subsubsection{Adaptive LG mode selection}
\label{sec:adaptive_LG_selection}

The ideal set of LG modes, $S$, depends on the number of probes and the row being fit. Choosing too few LG modes means the fit is not as good as it could be given the available Hessian probe data. Choosing too many LG modes or choosing the wrong LG modes leads to overfitting. For each row, we therefore perform a sequence of fits with LG mode sets
\begin{equation*}
S_0 \subset S_1 \subset S_2 \subset \dots 
\end{equation*}
which form a nested sequence. For each $S_\lglevel$, we fit $\thetavec^*$ and $\cvec^*$ using all of the data. Then, we score $S_\lglevel$ by performing $5$-fold cross-validation \cite{stone1974cross} on the linear subproblem for $\cvec$ at the fixed $\thetavec^*$. We also compute and score baseline fits which fix $\thetavec$ at the a-priori ellipsoid initial guess and fit $\cvec$ only. The candidate fit with the best cross-validation score is chosen. The added cost of the cross-validation is redoing the linear fit for $\cvec$ five times per candidate, each with four-fifths of the data, which is negligible compared to the cost of the nonlinear fit for $\thetavec^*$. 

Choosing a good nested sequence of LG mode sets is problem dependent and may require tuning and experimentation. Here, we choose $S_\lglevel$ to be the ``wedge'' which contains all valid $(\lgorderindex,\lgangleindex,\lgbasisindex)$ satisfying $2\lgorderindex+\lgangleindex \le \lglevel$. The sequence of $S_\lglevel$ terminates when the number of unknown parameters and coefficients being fit exceeds half the number of probes (i.e., we require the fit to be overdetermined by a factor of at least two), or earlier when the cross-validation score stops improving.

\subsubsection{Initial guesses} 
\label{sec:row_probe_initial_guess}

The baseline initial guess is constructed by factoring the a-priori surrogate ellipsoid covariance $\Sigmaapriori$, with center $\muapriori$ (presented in Section~\ref{sec:apriori_ellipsoid_estimation}).
Although the baseline initial guess usually performs well, sometimes it can be wildly off, particularly in regions where the problem is under-meshed. To increase robustness, we repeat the fits using a sequence of three spherical ``rungs'' as additional initial guesses, with the center fixed at the point-source location $x_k$. The three rung radii are the local mesh spacing, $\sigma_\text{surr,max}$, and $3 \sigma_\text{surr,max}$.
The converged solutions for the different rungs are scored by the same cross-validation score used for mode selection, and we select the best performer. This multi-level repetition of fits (initial guesses $\times$ LG mode sets) is reasonable because the fits are cheap and embarrassingly parallel.

\subsection{A-priori ellipsoids}
\label{sec:apriori_ellipsoid_estimation}

\begin{figure}[t!]
    \centering
    \input{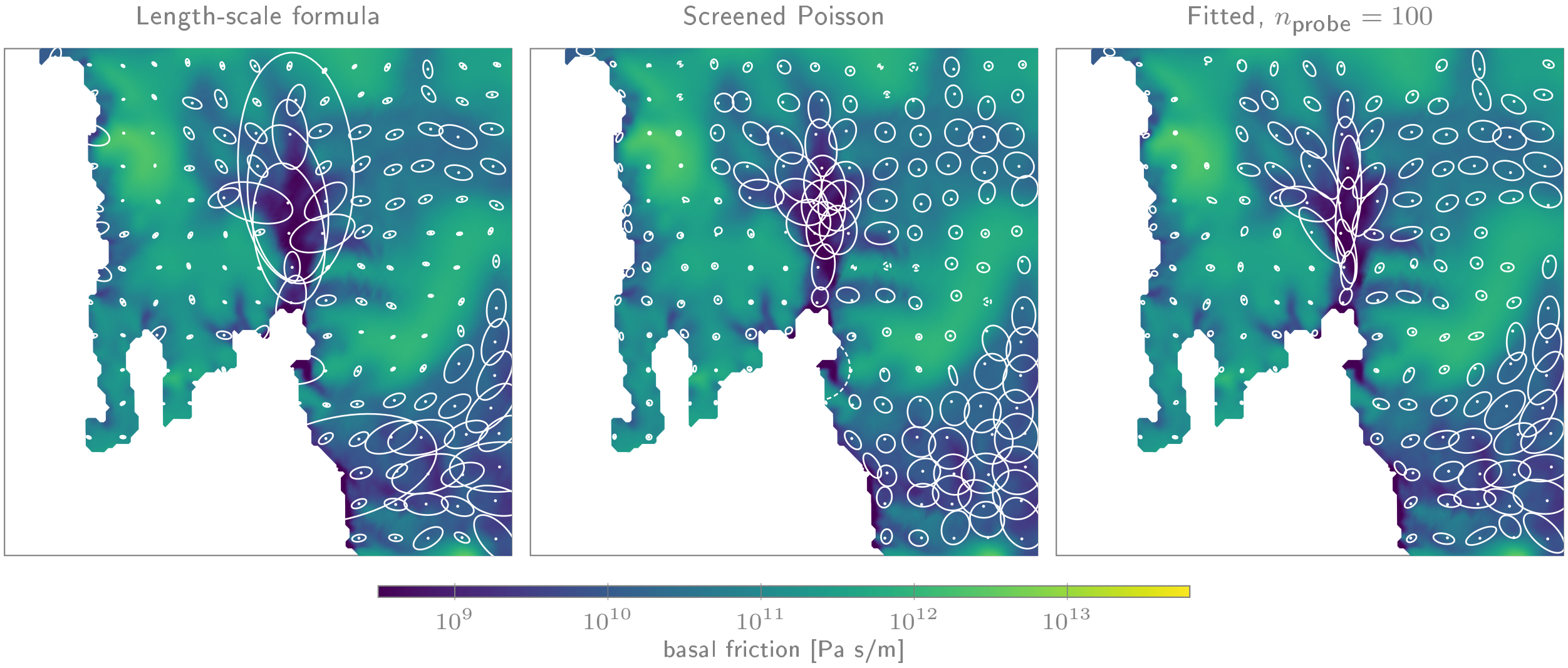}
    \caption{Hessian impulse response ellipses ($1\sigma$). Left: length-scale formula of Section~\ref{sec:thin_membrane} ($\sqrt{2}\,\ell$ along the flow and $\ell/\sqrt{2}$ across). Center: screened Poisson surrogate of Section~\ref{sec:screened_poisson}. Right: the positive part of the fitted impulse responses of Section~\ref{sec:varpro} with $\nprobe=100$ probes. The dashed circle in the middle plot is the isotropic fallback for a flagged bad ellipsoid. Background shows the MAP basal friction fitted using the L-curve selected regularization parameter $\regparam=10^{-2}$.}
    \label{fig:apriori}
\end{figure}

We construct a-priori ellipsoid estimates of each impulse response's support by applying the moment method from our previous work (Section \ref{sec:moment_method}) to a screened Poisson Hessian surrogate (Section \ref{sec:screened_poisson}). The screened Poisson diffusion constant is chosen so that the coupling length of the surrogate matches the along-flow coupling length under uniform thin membrane assumptions (Section \ref{sec:thin_membrane}). This combined approach overcomes limitations that arise when the moment method or thin membrane approaches are used in isolation.

\subsubsection{Polynomial moment probing}
\label{sec:moment_method}

In~\cite[Section 4.1]{AlgerHartlandPetraEtAl24}, we constructed ellipsoid-shaped support estimates for impulse responses of local operators with non-negative integral kernels by probing the operator with low order polynomial functions, then post-processing the outputs to extract moments. The underlying idea is to interpret each non-negative impulse
response as a scaled probability density, with its mean and
covariance characterizing the location, spatial extent, and
anisotropy of the response.
These moments are then used to construct an ellipsoid approximating
its effective support. A summary of the approach is as follows.
Let 
\begin{equation*}
C(x)=1, \qquad L^i(x)=x^i, \qquad Q^{ij}(x)=x^ix^j, \qquad i,j \in \{1,2\},
\end{equation*}
be constant, linear, and quadratic functions defined for $x$ in the two-dimensional flattened version of $\Gammab$ (flattening removes the basal topography and earth's curvature). Here $x^i$ denotes the $i$th component of $x=(x^1, x^2)$. The spatially varying volume $V$, mean $\mu$, and covariance $\Sigma$ of the Hessian impulse responses are computed as follows:
\begin{subequations}
\label{eq:vol_mean_var}
\begin{align}
V =& \left(\Hmisinf C\right)^* \\
\mu^i =& \left(\Hmisinf L^i\right)^* / V \\
\Sigma^{ij} =& \left(\Hmisinf Q^{ij}\right)^* / V - \mu^i\cdot \mu^j.
\end{align}
\end{subequations}
Here, $u/w$ denotes pointwise division, $u\cdot w$ denotes pointwise multiplication, and $u^*$ denotes the Riesz representative of $u$ (at the discrete level, $\Mdiscinv \mathbf{u}$). By performing six matrix vector products with $\Hmisdisc$, we recover the moments $V(x)$, $\mu(x)$, and $\Sigma(x)$ for all points $x$. 

In~\cite{AlgerHartlandPetraEtAl24}, we demonstrated this moment approach on a synthetic Stokes model problem. Unfortunately, the performance of the moment approach degrades substantially on large problems with real-world data and highly varying parameters. Large variations in the basal friction over short length scales near ice flow streams create negative numbers in the Hessian impulse response, which violates the non-negativity assumption of the moment method. The resulting ellipsoids no longer accurately reflect the impulse response supports in these regions. In many places, these negative numbers cause estimated covariances to become indefinite, making the ellipsoids undefined. Furthermore, polynomial probing of the Hessian requires twelve expensive incremental Stokes PDE solves (one forward and one adjoint for each of the six polynomial probes), adding significant cost.

\subsubsection{Thin membrane lengthscale}
\label{sec:thin_membrane}

Uniform thin membrane local Fourier analysis shows that the velocity response to a localized perturbation in basal friction has standard deviation
\begin{equation}
\label{eq:lengthscale}
\ell = \sqrt{4 \hice \eta /\beta}
\end{equation}
along the flow and $\ell/2$ across the flow, where $\hice$ is the thickness of the ice and $\eta$ is the effective viscosity in~\eqref{eq:glenslaw}. This is closely related to the membrane coupling length in the literature \cite{hindmarsh2006role,gudmundsson2008limit, gudmundsson2008analytical}, which is the exponential decay length of the same response and is shorter than $\ell$ by a factor of $\sqrt{2}$. (In the literature, $\boldsymbol{\tau}=2\eta\edot$; this also reads $\sqrt{4\hice\eta/\beta}$, but with an $\eta$ that is half of ours.) The misfit Hessian applies this response twice, so its impulse responses have standard deviation $\sqrt{2}\,\ell$ along the flow and $\ell/\sqrt{2}$ across the flow.

An ellipsoid initial guess could be constructed based on this membrane coupling theory. 
However, our numerical experiments indicate that the anisotropy varies considerably over the domain and is typically less than the $2\times$ scaling predicted by the membrane theory;
compare the left and right panels of Figure~\ref{fig:apriori}. Moreover, the lengthscale estimate is inaccurate in regions where $\beta$ varies dramatically over small lengthscales, such as near ice streams. 
The VarPro fitting can fix bad ellipsoid initial guesses to some degree, but if the ellipsoids are particularly bad (as near the aforementioned ice streams), then the windows and coarsening used for the fitting are wrong, a structural problem which VarPro cannot fix. This is addressed by our screened Poisson surrogate, described in the next section.

\subsubsection{Screened Poisson surrogate}
\label{sec:screened_poisson}

Recall that the Gauss-Newton Hessian takes the form $\HGNmisinf = \FTinf \Winf \Finf$, where $\Finf$ is the Jacobian of the mapping from basal parameter to surface observations, and $\Winf$ is a diagonal weighting operator. Straightforward application of the chain rule shows that the Jacobian $\Finf$ takes the form
$
\Finf = \B \A^{-1} \C,
$
where $\A$ is the coefficient operator for the linearization of the Stokes system at the current parameter $m$ and state $\uu$, $\B \uu$ 
is the operator that extracts surface velocities, and 
$
    \C: \delta m \mapsto 
    -\delta m \beta_0 \exp(m)u^\text{base}
$
is the linearization of the mapping that brings the parameter $m$ into the Stokes system via the basal Robin boundary condition, where $u^\text{base}$ denotes the tangential velocity at the base of the ice sheet (for more details, we refer the reader to~\cite[Appendix B]{PetraZhuStadlerEtAl12}). We construct a Hessian surrogate by replacing $\A$, $\B$, and $\C$, with surrogate versions:
\begin{equation*}
	\Hsurrmisinf := (\Fsurinf)^{T} \mathcal{W} \Fsurinf, \qquad \Fsurinf := \Bsurinf (\Asurinf)^{-1} \Csurinf.
\end{equation*}
We choose
$(\Asurinf)^{-1}$
to be the solution operator $s \mapsto u$ for the screened Poisson equation
\begin{equation*}
	-\nabla \cdot (2 \hice \eta) \nabla u + \beta u = s,
\end{equation*}
with homogeneous Neumann boundary conditions, and $\beta=\beta_0\exp(m)$. The operator $\Bsurinf$ maps functions defined on the basal surface to functions on the observed region of the top surface by lifting the values upwards.
We define $\Csurinf=-\delta m \beta_0 \exp(m)|u^\text{base}|$, same as before, except with $|u^\text{base}|$ replacing $u^\text{base}$ since the surrogate PDE is scalar-valued instead of vector-valued.

Under uniform conditions, the screened Poisson surrogate has the same width in every direction as the membrane response has along the flow. The diffusion constant is isotropic in view of the aforementioned discrepancy between the anisotropy predicted by thin membrane theory and that observed in practice. When $\beta$ varies substantially, as is the case near fast-flowing ice streams, the screened Poisson surrogate has the effect of smoothing long-lengthscale estimates in the fast streams with shorter lengthscale estimates in the neighboring slow flow regions. Because of this spatial smoothing, the screened Poisson surrogate lengthscale predicts the true lengthscale better than the thin membrane formula.

In Figure~\ref{fig:apriori}, we show the length-scale formula ellipsoids on the left, the screened Poisson surrogate ellipsoids in the center, and the fitted ellipsoids from VarPro on the right. Viewing the fitted ellipsoids on the right as the ``truth,'' we see that the length-scale formula predicts ellipsoids which are far too large in fast flow regions. In slow flow regions, where $\ell$ is often smaller than the mesh spacing, its ellipsoids are smaller than the discrete impulse responses. The screened Poisson surrogate, which accounts for the surrounding friction and is discretized on the same mesh, predicts ellipsoids which have much more appropriate sizes in both regions. However, it is important to keep in mind that this comparison is not completely fair, because the screened Poisson ellipsoids in the center were used as the initial guess for the VarPro fitted ellipsoids on the right. In Section~\ref{subsec:lgpsf_accuracy}, we compare both predictions with true impulse responses, without using the fits.

The a-priori surrogate mean $\muapriori$ and covariance $\Sigmaapriori$ are formed by applying the moment method from Section~\ref{sec:moment_method} to $\Hsurrmisinf$ instead of $\Hmisinf$. At the continuum level, the integral kernel for the screened Poisson surrogate is guaranteed to have non-negative entries. This follows from applying the strong maximum principle and Hopf's lemma~\cite[Chapter 3]{gilbarg1977elliptic} on the flattened basal domain with a small ball removed around the point source location. Hence, negative entries can only enter due to discretization error. Moreover, whereas matrix vector products with $\HGNmisinf$ require expensive linearized Stokes solves (a saddle point system with pressure and velocity degrees of freedom in three dimensions), matrix-vector products with $\Hsurrmisinf$ only require cheap screened Poisson PDE solves on the two-dimensional basal mesh.

Once computed, $\muapriori$ and $\Sigmaapriori$ are used to determine the fit windows and as initial guesses in the VarPro row fits. A small percentage of nodes are degenerate because they are fixed, have a vanishing volume, or an indefinite covariance. For degenerate nodes, we instead use the isotropic covariance $2\ell^2 \Idisc$. Additionally, covariance eigenvalues are floored at one quarter of the local mesh cell area. 

\subsection{Assembly, adaptive probing, and global low rank}
\label{sec:assembly_and_glr}

The row fitting method finds LG coefficients 
and ellipsoid parameters 
which determine, in principle, approximations 
of each row of the kernel.
In order for these approximations to be useful, we must convert these coefficients and parameters into an approximation 
of the overall Hessian,
which can be used for downstream linear algebra tasks. We do this in two steps: First we assemble a sparse matrix approximation of the kernel,
each row of which is a windowed version of the corresponding fitted impulse response approximation.
We construct a sparse approximation of the misfit Gauss-Newton Hessian by scaling the sparse kernel approximation with appropriate mass matrices, and then symmetrize it using weighted symmetrization.
Second, we compute a global ``low-rank'' approximation of the regularization preconditioned Gauss-Newton misfit Hessian using the symmetrized sparse approximation in place of the true Gauss-Newton misfit Hessian.
We write ``low-rank'' in quotation marks here because the rank may be quite large by conventional metrics yet remain computationally tractable in this setting. The low-rank operations are fast and parallelize well for ranks in the tens of thousands, and no expensive Stokes PDE solves are required. 

Adaptivity is supported by estimating the error in the approximation after the sparse matrix construction and symmetrization but before the global low-rank construction (see Section~\ref{subsec:qcE}). If the error is too large, we draw more probes and redo the fitting, sparse assembly, and weighted symmetrization. The global low-rank construction only proceeds once the desired error tolerance is met.

The global low-rank construction uses the same matrix-free machinery as existing conventional global low-rank methods, and the resulting global low-rank approximation fits into existing pipelines (e.g.,~\cite{IsaacPetraStadlerEtAl15, 
FlathEtAl11, 
GhattasWillcox21, 
SpantiniEtAl15, 
PetraMartinStadlerEtAl14} and references therein) for downstream operations. The key difference with conventional global low rank methods is that here expensive linearized Stokes PDE solves (required for applying the true misfit Hessian to a vector) are not needed.

\subsubsection{Sparse assembly and weighted symmetrization}
\label{sec:sparse_assembly}
A sparse matrix representation of the kernel approximation, $\widetilde{\boldsymbol{\Phi}}$, is formed by evaluating each  $\widetilde{\boldsymbol{\phi}}_k(\cvec_k^*, \thetavec_k^*)$ at all degree of freedom locations within the intersection of its window with the $4\sigma$ version of its fitted ellipsoid. Matrix entries corresponding to points outside this intersection are considered structural zeros of the sparse matrix. For an illustration of the nonzero points for one row, see the right panel of Figure \ref{fig:window_support}. Once $\widetilde{\boldsymbol{\Phi}}$ is constructed, it is converted to a sparse approximation of the misfit Hessian, $\HGNappmisdisc = \mathbf{M} \widetilde{\boldsymbol{\Phi}} \mathbf{M}$.

Although $\HGNmisdisc$ is symmetric, $\HGNappmisdisc$ is non-symmetric due to approximation error. Naive symmetrization (averaging $\HGNappmisdisc$ with its transpose), encounters problems in regions where the Hessian impulse responses vary widely in magnitude over short lengthscales, such as near fast flow ice streams. Under naive symmetrization, large magnitude rows pollute small magnitude rows, and approximation accuracy suffers. To address this issue, we perform the following weighted symmetrization: 
\begin{equation*}
\left(\Happmissymdisc\right)_{ij}
=
\frac{
w_i \left(\HGNappmisdisc\right)_{ij}
+
w_j \left(\HGNappmisdisc\right)_{ji}
}{w_i+w_j}.
\end{equation*}
We use inverse variance weights,
$
w_i=(s_i^2+ \epssym^2 s_{\subuptext{med}}^2)^{-1}
$,
where $s_i$ is the $l^2$ norm of the $i$th row of $\HGNappmisdisc$, and $s_\text{med}$ is the median of $s_i$ over all rows with $s_i>0$. The idea here is that the accuracy of each row fit is relative to the rows' own scale, so the error variance is proportional to $s_i^2$. Inverse variance weights yield the minimum variance combination of two independent estimates for the $(i,j)$ matrix entry. The parameter $\epssym$ prevents weight blowup for rows with small norms; we use $\epssym=10^{-2}$.

\subsubsection{Error estimation and adaptive probing} 
\label{subsec:qcE}

Throughout the fitting procedure and numerical results, we make use of the following randomized energy norm metric to assess the difference between a true operator $\mathbf{A}$ and an approximation $\widetilde{\mathbf{A}}$:
\begin{equation*}
\text{qcE}=\frac{||\mathbf{A} \mathbf{X} - \widetilde{\mathbf{A}}\mathbf{X}||_\text{HS}}{||\mathbf{A} \mathbf{X}||_\text{HS}}.
\end{equation*}
Here, $\mathbf{X}$ is a tall matrix with columns consisting of held-out random white noise probes which are not used in the fitting process, and $||\cdot||_\text{HS}$ is the discrete version of the Hilbert-Schmidt norm for the operator, i.e., the Frobenius norm after appropriate mass or inverse mass weighting so that the discrete norms faithfully represent the $L^2$ norms of the underlying functions or functionals. We call the metric ``qcE'' for ``quality control energy norm.'' The cost of computing the qcE is one operator apply with $\mathbf{A}$ per held-out probe, and the number of held-out probes varies depending on the situation. For the in-algorithm quality control assessment that drives adaptivity, described below, we use a small number of held-out probes (5 probes) to reduce costs. For out-of-algorithm error assessment in the numerical results section we use more held-out probes, as stated with each result, to increase the accuracy of reported numbers.

After fitting the sparse Hessian approximation, we estimate qcE for the error in the approximation of $\Phidisc$ by $\Phiappdisc^{\subuptext{sym}}=\Mdiscinv \Happmissymdisc \Mdiscinv$.
If the qcE exceeds a user-specified tolerance, we compute more probes and redo the fit and sparse matrix construction. This process continues until the desired error tolerance is met or a maximum number of probes is exceeded. In our implementation, we draw probes in groups of $15$, and use the last $5$ probes of the most recent group for the error estimation (so the number of probes used for fitting increases as $10\rightarrow 25 \rightarrow 40 \rightarrow 55 \rightarrow \dots$).

\subsubsection{Global low-rank construction}

We recall that the Hessian is composed of two parts, the misfit Hessian and the Hessian of the regularization term, as shown in~\eqref{eq:hessian_decomposition}. Let $\Hregdisc = \mathbf{R}\mathbf{R}^T$ be a factorization of the regularization Hessian $\Hregdisc$. We recall that the regularization parameter $\gamma$ is included in $\mathbf H^{\mathrm{reg}}$ and hence in its factor $\mathbf R$. Furthermore, denote the regularization preconditioned misfit Hessian approximation by 
\begin{equation*}
\Tmisdisc=\mathbf{R}^{-1}\Happmissymdisc\mathbf{R}^{-T}.
\end{equation*}
We construct the following overall Hessian approximation based on a global low-rank approximation of $\Tmisdisc$:
\begin{align*}
\Hdisc &\approx \Happmissymdisc + \Hregdisc
= \mathbf{R}\left(\Tmisdisc + \mathbf{I}\right)\mathbf{R}^T 
\approx \mathbf{R}\left(\mathbf{U}|\mathbf{\Lambda}|\mathbf{U}^T + \mathbf{I}\right)\mathbf{R}^T.
\end{align*} 
Here $\Tmisdisc=\mathbf{U}\mathbf{\Lambda} \mathbf{U}^T$ is the eigenvalue decomposition of $\Tmisdisc$, truncated when $|\lambda_{k}| < 1$ or when a maximum rank is reached. The truncated eigenvalue decomposition is computed matrix-free with randomized subspace iteration with Rayleigh-Ritz \cite{HalkoMartinssonTropp11} (other matrix-free methods such as Lanczos may also be used). Within the eigenvalue computation, each application of $\Tmisdisc$ to a vector is cheap: it requires a solve with $\mathbf{R}^T$, followed by a sparse matrix-vector product with $\Happmissymdisc$, followed by a solve with $\mathbf{R}$. We take the absolute value of the computed eigenvalues, $\boldsymbol{\Lambda} \rightarrow |\boldsymbol{\Lambda}|$, to ensure positive definiteness of the Hessian approximation. Since the true misfit Gauss-Newton Hessian is positive semidefinite and $\Hregdisc$ is positive definite, negative eigenvalues in $\boldsymbol{\Lambda}$ are caused by error in the approximation. We use the absolute value, rather than zeroing negative eigenvalues, because large negative eigenvalues typically correspond to informed directions that are incorrectly given a negative sign.

\runinheading{Regularization factorization}
For the ice sheet inverse problem considered here, the regularization operator $\Hregdisc$ is a Laplacian stiffness matrix (with a small mass shift) on the basal surface, and we use its sparse Cholesky factor for $\mathbf{R}$ via CHOLMOD \cite{chen2008algorithm,davis2009dynamic}. This is comparatively cheap since the basal surface is two-dimensional, and the number of basal degrees of freedom range from roughly $10^5$--$10^6$ across the meshes tested. For much larger problems, or problems where the variable being optimized is the discretization of a function in three dimensions, sparse factorization may be intractable. 
In this case, the eigenvalue decomposition of $\Tmisdisc$ can be replaced with a generalized eigenvalue problem of the pencil $(\Happmissymdisc, \Hregdisc)$, and the global low-rank formulas can be re-worked accordingly, so that one only needs complete operator applies, $\mathbf{p} \mapsto \Hregdisc\mathbf{p}$, and solves, $\mathbf{p} \mapsto (\Hregdisc)^{-1} \mathbf{p}$. Parallel Cholesky is another avenue for scaling.

In the bi-Laplacian regularization case where the regularization is implemented as a product of mass shifted Laplacians (as is common in Bayesian inversion, where this regularization corresponds to a sufficiently-smoothing Mat\'ern prior), the regularization is already factored by construction, and required operations with $\mathbf{R}$ may be provided by the same machinery that is used under the hood for performing operations with $\Hregdisc$.

\subsection{Downstream operations}
\label{sec:downstreamops}

Having constructed the LGPSF-GLR approximation of the Hessian, we now describe how to exploit its structure to efficiently perform matrix-vector products, linear solves, factorization, and log-determinant computations. To this end, let
\begin{equation*}
\HGLRappdisc=\mathbf{R}\left(\mathbf{U}|\mathbf{\Lambda}|\mathbf{U}^T + \mathbf{I}\right)\mathbf{R}^T
\end{equation*}
denote the LGPSF-GLR approximation of the Hessian $\mathbf{H}$, and let
\begin{equation*}
\mathbf{T} = \mathbf{U}|\mathbf{\Lambda}|\mathbf{U}^T + \mathbf{I}
\end{equation*}
denote the version of $\HGLRappdisc$ in $\mathbf{R}$-preconditioned coordinates. The following formula holds for spectral functions of $\mathbf{T}$:
\begin{equation*}
f(\mathbf{T}) = f(1)\mathbf{I} + \mathbf{U}\operatorname{diag}(f(|\lambda_i| + 1) - f(1))\mathbf{U}^T.
\end{equation*}
For example, $\mathbf{T}^{1/2}=\mathbf{I} + \mathbf{U}\operatorname{diag}(\sqrt{|\lambda_i|+1}-1)\mathbf{U}^T$.
This allows us to efficiently perform the following matrix operations:
\begin{center}
\renewcommand{\arraystretch}{1.6}%
\begin{tabular}{@{}l r@{\hspace{0.4em}}l@{}}
  \textbf{Applies:} 
    & $\HGLRappdisc\mathbf{z}$ 
    & $= \mathbf{R}(\mathbf{T}(\mathbf{R}^T\mathbf{z}))$. \\
  \textbf{Solves:} 
    & $\left(\HGLRappdisc\right)^{-1}\mathbf{z}$ 
    & $= \mathbf{R}^{-T}(\mathbf{T}^{-1}(\mathbf{R}^{-1}\mathbf{z}))$. \\
  \textbf{Factorization:} 
    & $\HGLRappdisc$ 
    & $= \mathbf{G}\mathbf{G}^T$, where $\mathbf{G}=\mathbf{R}\mathbf{T}^{1/2}$. \\
  \textbf{Log determinant:} 
    & $\log \det \mathbf{T}$ 
    & $= \sum_{i} \log(|\lambda_i|+1)$. \\
\end{tabular}
\end{center}
In this paper, we require solves in order to use $\widetilde{\mathbf{H}}^\text{GLR}$ as a preconditioner for the Newton linear system. Applies, factor applies and factor solves (which follow from the factorization and spectral formula for $\mathbf{T}^{1/2}$ and $\mathbf{T}^{-1/2}$), and the preconditioned log determinant are additionally required for MCMC using $\widetilde{\mathbf{H}}$~\cite{KimEtAl23} as a proposal distribution precision matrix, and optimal experimental design~\cite{Alexanderian21, HuanJagalurMarzouk24}, where the spectrum of the prior preconditioned Hessian is used as a measure of the information that is learned from the data.

\subsection{Rebuild strategy}
\label{sec:ski_rental}

To reduce build costs, it is desirable to re-use the LGPSF approximation across multiple Newton iterations.
However, using a stale preconditioner costs extra CG iterations. We balance these costs by building the approximation in the first iteration, then rebuilding whenever the cumulative excess cost from not rebuilding exceeds the cost of the previous build.  This approach is a variant of the standard break-even strategy for the ``ski-rental'' problem in computer science. The cost of the break-even strategy is no more than twice the cost of the best rebuild schedule chosen in hindsight, and it performs at least as well as any deterministic strategy \cite{karlin1988competitive,karp1992line}.

Details of the rebuild strategy are as follows. Each time we build the approximation, we measure how long the build takes in wall time. We assess the fresh convergence rate, which is the convergence rate of the CG solve in the same Newton iteration where the approximation is built, measured in iterations per decade of unpreconditioned residual reduction. In subsequent Newton iterations, we predict how many CG iterations would be required if CG converged at the fresh rate. Then, we estimate excess time by counting CG iterations beyond the prediction and multiplying the count by the current solve's wall time per CG iteration. We keep a running tally of cumulative excess time, which is the sum of the excess times for all Newton iterations since the previous build. Once the cumulative excess time exceeds the previous build time, we stop the current CG solve. The last CG iterate from the stopped solve becomes the Newton search direction, and a rebuild is triggered for the next Newton iteration. 

We note a few edge cases. 
If the fresh CG solve ends abnormally due to negative curvature, the fresh rate is conservatively set to zero so that all subsequent CG iterations count as excess. If a subsequent solve converges faster than predicted, excess time for that solve is set to zero (no credit is earned). If a subsequent solve terminates abnormally, we implicate the Hessian rather than the preconditioner, and set excess time to zero for that solve.

The main advantage of this break-even ski-rental strategy is that it automatically adapts to the actual costs, without any tuning constants. The main disadvantage is that the rebuild schedule depends on measured wall time, and is therefore not reproducible. 

\subsection{Parallel implementation}
\label{sec:parallel_implementation}

Parallel implementation of the LGPSF approximation build process consists of two phases: (1) LG row fits for constructing a sparse high-rank approximation of the Hessian, followed by (2) a global low-rank approximation used to perform the downstream operations.

\runinheading{Row fits and sparse matrix construction}  
Determining the degrees of freedom in the fit windows for each row (Section~\ref{sec:windows_and_coarsening}) is done using
axis-aligned bounding box (AABB) dual-tree descent \cite{appel1985efficient}. Then, all single row fits (Section~\ref{sec:single_row_fitting}) are performed in an embarrassingly parallel manner over all the MPI ranks.
Locations with high flow velocities near the coast have large windows with high mesh densities leading to large row-fitting costs. This causes severe load imbalance because these expensive rows tend to be in the same spatial area, and therefore on the same MPI ranks. Coarsening helps address the load imbalance by capping the work required for rows with extremely large numbers of points.
We further reduce the load imbalance by employing water-filling row-redistribution \cite{Gallager1968}, which redistributes a small number of high work rows from processors with the highest work to the ones with least work. 
Weighted symmetrization is done via a single MPI AlltoAll call. 

\runinheading{Global low-rank conversion} 
We compute the truncated eigenvalue decomposition of $\Tmisdisc$ to truncation tolerance~$\lambda\leq1$ via randomized Rayleigh-Ritz. Sketch widths increase via the schedule $\nsketch=4\text{k}, 8\text{k}, 16\text{k}, 32\text{k}, 48\text{k (max)}$, stopping when all eigenvalues beyond $0.7 \nsketch$ drop below 1 (or when the cap of $\nsketch=48\text{k}$ is reached), and increasing $\nsketch$ otherwise. Every random matrix-vector product step requires triangular solves with $\mathbf{R}$ and $\mathbf{R}^{T}$. These Cholesky factors are computed once via CHOLMOD at the beginning of the process. The orthogonalization step is carried out in a blocked fashion to reduce memory usage. Each panel has 128 columns. Earlier columns are projected via block classical Gram-Schmidt, requiring only local dense matrix-matrix multiplication and allreduce operations. Orthogonalization within a panel is done via CholQR2 which is efficient for small Cholesky factors found within panels. The truncated eigendecomposition is then carried out on a 2D BLACS grid using ELPA \cite{auckenthaler2011parallel,marek2014elpa}. Eigenvectors of sketched matrix (i.e., the reduced space problem) remain distributed on the BLACS grid, and eigenvalues are stored redundantly on every processor. The reduced space eigenvectors are not merged with the outer orthogonal basis, so the resulting matrix vector products are computed by composition.

While the choices we describe worked well for our problem, other options exist. For problems with much larger ranks, one could consider hierarchical matrices. However, at our current scale, H-matrices were not competitive due to their overhead. H-matrix eigenvalue decompositions are not well-supported in existing software packages. Investigations into other structured low-rank approximations, like block low-rank matrices, is left for future work.

\section{Numerical results}
\label{sec:numerical_results}

We solve the deterministic inverse problem of inferring the basal friction of the Antarctic ice sheet from surface velocity measurements, as described in Section~\ref{sec:background}. Throughout we use $\epsmis = 1\,\text{(km/yr)}^2$, $\epsreg = 2 \times 10^{-7}\,\text{km}^{-2}$ and $\gamma$ in $\text{km}^2$. Within Newton solves, LGPSF builds add probes until $\text{qcE} \le 0.25$ or $100$ probes have been used for fitting. First, we solve the inverse problem with our LGPSF preconditioning strategy (Section~\ref{sec:hessian_approximation}) for a sweep of regularization parameters $\gamma$, and select $\gamma=10^{-2}$ from the resulting L-curve (Section~\ref{subsec:gamma_sweep}). Throughout, we refer to the converged solution of each deterministic optimization problem as its ``MAP.'' The terminology derives from the connection to Bayesian inversion where the converged solution of a similar optimization problem is the point of maximum a-posteriori probability (e.g.,~\cite{IsaacPetraStadlerEtAl15}). Next, we repeat the $\gamma=10^{-2}$ runs with different random probes, and compare these LGPSF runs with a regularization preconditioned run (Section~\ref{subsec:convergence_comparison}). Then, we build LGPSF approximations at the $\gamma=10^{-2}$ MAP and study their accuracy (Section~\ref{subsec:lgpsf_accuracy}). Finally, we assess how the accuracy and cost of LGPSF scale with mesh refinement, the regularization parameter, and the ice sheet area (Section~\ref{subsec:scaling}).

\begin{figure}[ht]
    \centering
\providecommand{\meshfigwidth}{\linewidth}\providecommand{\meshfigdir}{}%
\definecolor{meshred}{HTML}{C0392B}\definecolor{meshblue}{HTML}{1F5FA6}%
\pgfmathsetlengthmacro{\meshcol}{(\meshfigwidth - 3*6pt - 4pt)/4}%
\begin{tikzpicture}
\begin{axis}[name=mid, at={(0,0)}, anchor=north west, scale only axis, width=0.442549\meshfigwidth, height=0.442549\meshfigwidth, xmin=-1950.0, xmax=-1350.0, ymin=-560.0, ymax=40.0, xtick=\empty, ytick=\empty, axis line style={meshred, line width=0.8pt}, axis on top]
\addplot graphics[xmin=-1950.0, xmax=-1350.0, ymin=-560.0, ymax=40.0] {\meshfigdir mesh_paper_M40_mid.png};
\draw[meshblue, line width=0.8pt] (axis cs:-1750.0,-360.0) rectangle (axis cs:-1550.0,-160.0);
\coordinate (sbl) at (axis cs:-1750.0,-360.0); \coordinate (sbr) at (axis cs:-1550.0,-360.0);
\end{axis}
\begin{axis}[name=top, at={(\meshfigwidth - 4pt, 0)}, anchor=north east, scale only axis, width=0.516426\meshfigwidth, axis equal image, hide axis, clip=false, xmin=-2465.4, xmax=2576.6, ymin=-2146.9, ymax=2173.8]
\addplot graphics[xmin=-2465.4, xmax=2576.6, ymin=-2146.9, ymax=2173.8] {\meshfigdir mesh_paper_M40_continent.png};
\draw[meshred, line width=0.8pt] (axis cs:-1950.0,-560.0) rectangle (axis cs:-1350.0,40.0);
\coordinate (mtl) at (axis cs:-1950.0,40.0); \coordinate (mbl) at (axis cs:-1950.0,-560.0);
\node[font=\footnotesize, text=meshred, anchor=south, inner sep=1pt, fill=white, fill opacity=0.8, text opacity=1] at (axis cs:-1650.0,70.0) {Pine Island};
\draw[black, line width=0.6pt] (axis cs:-1683.6,-346.8) rectangle (axis cs:-1535.9,-199.0);
\node[anchor=east, font=\footnotesize\bfseries, inner sep=1pt, fill=white, fill opacity=0.8, text opacity=1] at (axis cs:-1698.6,-272.9) {A};
\draw[black, line width=0.6pt] (axis cs:-1681.6,-318.3) rectangle (axis cs:-1561.6,-198.3);
\node[anchor=west, font=\footnotesize\bfseries, inner sep=1pt, fill=white, fill opacity=0.8, text opacity=1] at (axis cs:-1546.6,-258.3) {B};
\draw[black, line width=0.6pt] (axis cs:2462.9,-254.2) rectangle (axis cs:2582.9,-134.2);
\node[anchor=east, font=\footnotesize\bfseries, inner sep=1pt, fill=white, fill opacity=0.8, text opacity=1] at (axis cs:2447.9,-194.2) {C};
\draw[black, line width=0.6pt] (axis cs:-570.3,903.5) rectangle (axis cs:-337.4,1136.4);
\node[anchor=east, font=\footnotesize\bfseries, inner sep=1pt, fill=white, fill opacity=0.8, text opacity=1] at (axis cs:-585.3,1019.9) {D};
\draw[black, line width=0.6pt] (axis cs:1599.2,664.2) rectangle (axis cs:1739.2,804.2);
\node[anchor=east, font=\footnotesize\bfseries, inner sep=1pt, fill=white, fill opacity=0.8, text opacity=1] at (axis cs:1584.2,734.2) {E};
\draw[black, line width=0.6pt] (axis cs:395.3,-1331.0) rectangle (axis cs:515.3,-1211.0);
\node[anchor=east, font=\footnotesize\bfseries, inner sep=1pt, fill=white, fill opacity=0.8, text opacity=1] at (axis cs:380.3,-1271.0) {F};
\draw[black, line width=0.6pt] (axis cs:474.5,260.1) rectangle (axis cs:693.6,479.3);
\node[anchor=east, font=\footnotesize\bfseries, inner sep=1pt, fill=white, fill opacity=0.8, text opacity=1] at (axis cs:459.5,369.7) {G};
\end{axis}
\draw[meshred, line width=0.4pt] (mtl) -- (mid.north east) (mbl) -- (mid.south east);
\begin{axis}[name=zoom0, at={($(0,0 |- mid.south) + (0*\meshcol + 0*6pt, -14pt)$)}, anchor=north west, scale only axis, width=\meshcol, height=\meshcol, xmin=-1750.0, xmax=-1550.0, ymin=-360.0, ymax=-160.0, xtick=\empty, ytick=\empty, axis line style={meshblue, line width=0.8pt}, axis on top]
\addplot graphics[xmin=-1750.0, xmax=-1550.0, ymin=-360.0, ymax=-160.0] {\meshfigdir mesh_paper_M40_zoom.png};
\end{axis}
\node[anchor=north, align=center, font=\footnotesize, inner sep=1pt] at ($(zoom0.south) + (0,-2pt)$) {M40\\[-1pt]{\footnotesize 1,190,403 parameters}\\[-2pt]{\footnotesize 294,277 elements}\\[-2pt]{\footnotesize median element 1.6 km}};
\begin{axis}[name=zoom1, at={($(0,0 |- mid.south) + (1*\meshcol + 1*6pt, -14pt)$)}, anchor=north west, scale only axis, width=\meshcol, height=\meshcol, xmin=-1750.0, xmax=-1550.0, ymin=-360.0, ymax=-160.0, xtick=\empty, ytick=\empty, axis line style={meshblue, line width=0.8pt}, axis on top]
\addplot graphics[xmin=-1750.0, xmax=-1550.0, ymin=-360.0, ymax=-160.0] {\meshfigdir mesh_paper_M50_zoom.png};
\end{axis}
\node[anchor=north, align=center, font=\footnotesize, inner sep=1pt] at ($(zoom1.south) + (0,-2pt)$) {M50\\[-1pt]{\footnotesize 805,011 parameters}\\[-2pt]{\footnotesize 198,371 elements}\\[-2pt]{\footnotesize median element 2.1 km}};
\begin{axis}[name=zoom2, at={($(0,0 |- mid.south) + (2*\meshcol + 2*6pt, -14pt)$)}, anchor=north west, scale only axis, width=\meshcol, height=\meshcol, xmin=-1750.0, xmax=-1550.0, ymin=-360.0, ymax=-160.0, xtick=\empty, ytick=\empty, axis line style={meshblue, line width=0.8pt}, axis on top]
\addplot graphics[xmin=-1750.0, xmax=-1550.0, ymin=-360.0, ymax=-160.0] {\meshfigdir mesh_paper_M75_zoom.png};
\end{axis}
\node[anchor=north, align=center, font=\footnotesize, inner sep=1pt] at ($(zoom2.south) + (0,-2pt)$) {M75\\[-1pt]{\footnotesize 409,545 parameters}\\[-2pt]{\footnotesize 99,984 elements}\\[-2pt]{\footnotesize median element 3.3 km}};
\begin{axis}[name=zoom3, at={($(0,0 |- mid.south) + (3*\meshcol + 3*6pt, -14pt)$)}, anchor=north west, scale only axis, width=\meshcol, height=\meshcol, xmin=-1750.0, xmax=-1550.0, ymin=-360.0, ymax=-160.0, xtick=\empty, ytick=\empty, axis line style={meshblue, line width=0.8pt}, axis on top]
\addplot graphics[xmin=-1750.0, xmax=-1550.0, ymin=-360.0, ymax=-160.0] {\meshfigdir mesh_paper_M150_zoom.png};
\end{axis}
\node[anchor=north, align=center, font=\footnotesize, inner sep=1pt] at ($(zoom3.south) + (0,-2pt)$) {M150\\[-1pt]{\footnotesize 163,305 parameters}\\[-2pt]{\footnotesize 38,662 elements}\\[-2pt]{\footnotesize median element 5.8 km}};
\draw[meshblue, line width=0.4pt] (sbl) -- (zoom0.north west) (sbr) -- (zoom0.north east);
\end{tikzpicture}%
    \caption{Zoomed in basal meshes on regions of size $600 \times 600$ km (top left) and $200 \times 200$ km (bottom row), centered at the Pine island glacier. Top right: Impulse response locations in the gallery (see Figure~\ref{fig:gallery}). We use mesh M40 (the most refined mesh) for all results except for the mesh refinement study (see Table~\ref{tab:mesh}), where all meshes are used. Reported element size is the square root of the element area.}
    \label{fig:meshes}
\end{figure}
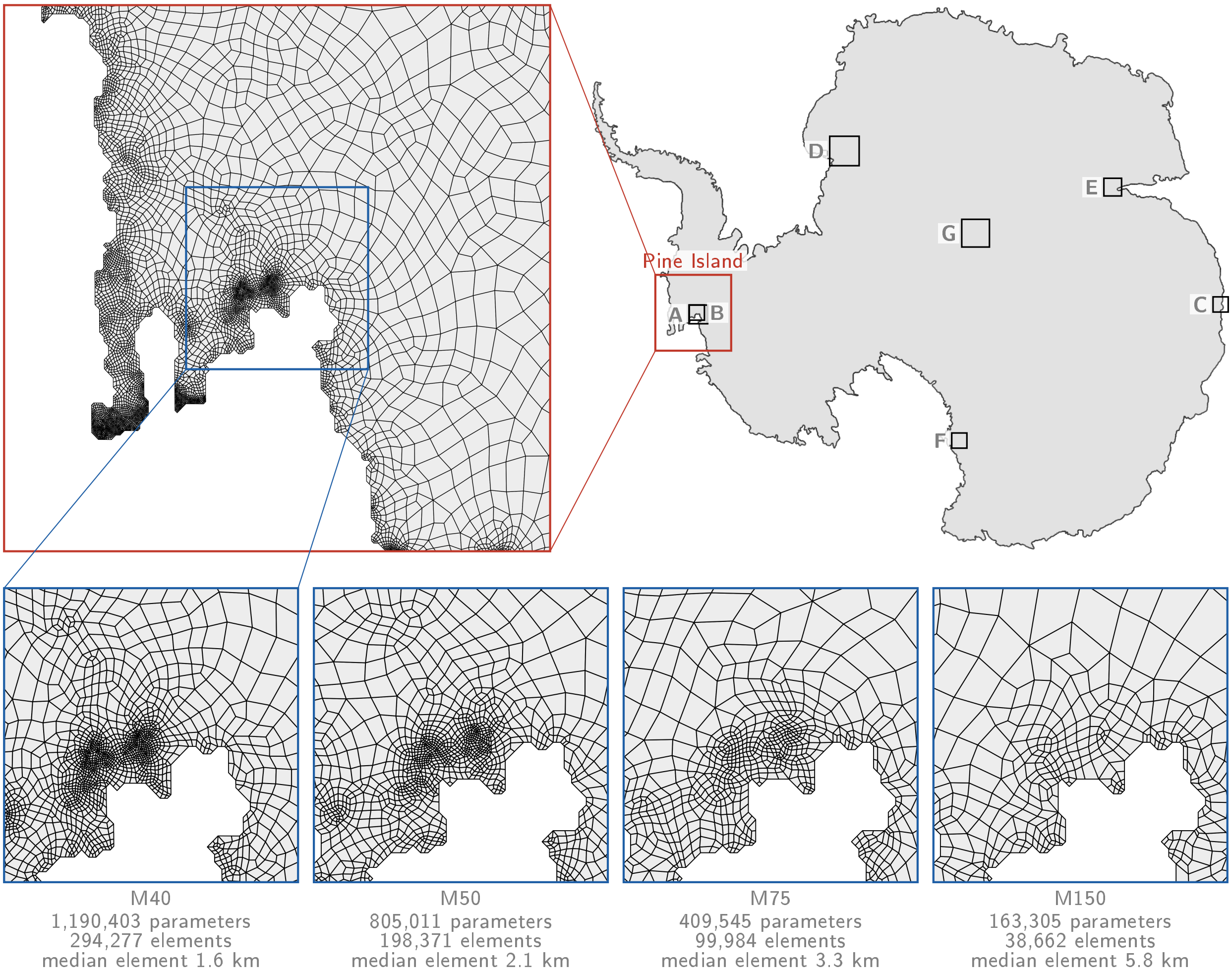

\paragraph{Meshes} We use four meshes, M40, M50, M75, and M150, ordered from finest to coarsest (Figure~\ref{fig:meshes}). Unless otherwise stated, results use M40 (1.2M basal parameters, 11M state degrees of freedom). The exceptions are the mesh refinement study, which uses all meshes, and the area study, which uses subdomains cut from M40. Previous work~\cite{IsaacPetraStadlerEtAl15} used the coarser M75 mesh (400K basal parameters). To create each mesh, we generate a 2D triangle mesh from an outline of Antarctica using Triangle~\cite{shewchuk1996triangle}. The local triangle side length is at most $40$ times the local ice thickness for M40, $50$ times for M50, and so on. The triangles are converted to quadrilaterals, which are extruded into a one-layer 3D hexahedral mesh managed by p8est, the 3D version of p4est~\cite{burstedde2011p4est}. The meshes are highly non-uniform, with higher mesh density near the boundary and lower density in the interior.

\paragraph{Data sources} Surface geometry, ice thickness, surface temperature, accumulation rate, and geothermal heat flux are from the ALBMAP v1 data set\footnote{doi:10.1594/PANGAEA.734145}~\cite{le2010improved}. Its thickness and bed are built on BEDMAP~\cite{lythe2001bedmap}. We use the \texttt{ghffm} heat flux~\cite{maule2005heat}. Surface velocity is from the MEaSUREs v1 InSAR mosaic (NSIDC-0484)\footnote{doi:10.5067/MEASURES/CRYOSPHERE/nsidc-0484.001}~\cite{rignot2011ice,Rignot_Mouginot_Scheuchl_2011}. The tangential component of the observed velocity $\uobs$ is constructed by processing the 3D coordinates for surface degrees of freedom to determine corresponding 2D data space coordinates, then interpolating the gridded MEaSUREs v1 InSAR mosaic data. The normal component of $\uobs$ is set to zero. Regions without data, and surface nodes where the observed speed is below $0.5$ m/yr, are masked and not included in the domain $\Gammat'$. 

\paragraph{Compute resources} Computations are run on Stampede3 at the Texas Advanced Computing Center (TACC). Unless otherwise stated, runs use 24 Skylake (skx) nodes with 48 cores each, for a total of 1152 MPI ranks. The exceptions are: (1) the mesh refinement study, where the number of nodes varies with the mesh; and (2) the area study, where we use 1, 2, 4, and 14 nodes for cut radii of 300, 500, 1000, and 2000~km.

\subsection{Regularization sweep}
\label{subsec:gamma_sweep}

\begin{figure}[ht]
    \centering
\providecommand{\regfigwidth}{\linewidth}\providecommand{\regfigdir}{}%
\begin{tikzpicture}
\pgfplotsset{colormap={lgadrag}{rgb=(0.2670,0.0049,0.3294) rgb=(0.2770,0.0503,0.3757) rgb=(0.2823,0.0950,0.4173) rgb=(0.2829,0.1359,0.4534) rgb=(0.2788,0.1755,0.4834) rgb=(0.2706,0.2141,0.5071) rgb=(0.2590,0.2515,0.5247) rgb=(0.2450,0.2877,0.5373) rgb=(0.2297,0.3224,0.5457) rgb=(0.2143,0.3556,0.5512) rgb=(0.1994,0.3876,0.5546) rgb=(0.1856,0.4186,0.5568) rgb=(0.1727,0.4488,0.5579) rgb=(0.1607,0.4785,0.5581) rgb=(0.1490,0.5081,0.5573) rgb=(0.1378,0.5375,0.5549) rgb=(0.1276,0.5669,0.5506) rgb=(0.1206,0.5964,0.5436) rgb=(0.1206,0.6258,0.5335) rgb=(0.1323,0.6550,0.5197) rgb=(0.1579,0.6838,0.5017) rgb=(0.1966,0.7118,0.4792) rgb=(0.2461,0.7389,0.4520) rgb=(0.3041,0.7647,0.4199) rgb=(0.3692,0.7889,0.3829) rgb=(0.4401,0.8111,0.3410) rgb=(0.5160,0.8312,0.2943) rgb=(0.5958,0.8487,0.2433) rgb=(0.6785,0.8637,0.1895) rgb=(0.7624,0.8764,0.1371) rgb=(0.8456,0.8873,0.0997) rgb=(0.9261,0.8973,0.1041) rgb=(0.9932,0.9062,0.1439)}}
\pgfmathsetlengthmacro{\regfiggap}{0.012*\regfigwidth}
\pgfmathsetlengthmacro{\regfigpanel}{(\regfigwidth - 3*\regfiggap - 40.0pt) / 4}
\begin{axis}[name=m0, scale only axis, width=\regfigpanel, axis equal image, hide axis, xmin=-2475.4, xmax=2586.6, ymin=-2156.9, ymax=2183.8, title style={font=\footnotesize}, title={$\gamma = 10^{0}$}]
\addplot graphics[xmin=-2475.4, xmax=2586.6, ymin=-2156.9, ymax=2183.8] {\regfigdir reg_sweep_paper_g1e0.png};
\end{axis}
\begin{axis}[name=m1, at={(m0.south east)}, anchor=south west, xshift=\regfiggap, scale only axis, width=\regfigpanel, axis equal image, hide axis, xmin=-2475.4, xmax=2586.6, ymin=-2156.9, ymax=2183.8, title style={font=\footnotesize}, title={$\gamma = 10^{-1}$}]
\addplot graphics[xmin=-2475.4, xmax=2586.6, ymin=-2156.9, ymax=2183.8] {\regfigdir reg_sweep_paper_g1e-1.png};
\end{axis}
\begin{axis}[name=m2, at={(m1.south east)}, anchor=south west, xshift=\regfiggap, scale only axis, width=\regfigpanel, axis equal image, hide axis, xmin=-2475.4, xmax=2586.6, ymin=-2156.9, ymax=2183.8, title style={font=\footnotesize}, title={$\gamma = 10^{-2}$}]
\addplot graphics[xmin=-2475.4, xmax=2586.6, ymin=-2156.9, ymax=2183.8] {\regfigdir reg_sweep_paper_g1e-2.png};
\end{axis}
\begin{axis}[name=m3, at={(m2.south east)}, anchor=south west, xshift=\regfiggap, scale only axis, width=\regfigpanel, axis equal image, hide axis, xmin=-2475.4, xmax=2586.6, ymin=-2156.9, ymax=2183.8, title style={font=\footnotesize}, title={$\gamma = 10^{-3}$}, colormap name=lgadrag, point meta min=8.5000, point meta max=13.8000, colorbar, colorbar style={width=0.12cm, xshift=-0.15cm, tick label style={font=\scriptsize}, title={\scriptsize [Pa s/m]}, title style={yshift=-1ex}, ytick={9,10,11,12,13}, yticklabels={$10^{9}$,$10^{10}$,$10^{11}$,$10^{12}$,$10^{13}$}, minor ytick={}}]
\addplot graphics[xmin=-2475.4, xmax=2586.6, ymin=-2156.9, ymax=2183.8] {\regfigdir reg_sweep_paper_g1e-3.png};
\end{axis}
\end{tikzpicture}%
    \caption{The MAP basal friction coefficient for $\gamma \in \{10^0, 10^{-1}, 10^{-2}, 10^{-3}\}$. From the L-curve (Figure~\ref{fig:lcurve_paper}), we choose $\gamma = 10^{-2}$ and use it throughout.}
    \label{fig:reg_maps_paper}
\end{figure}
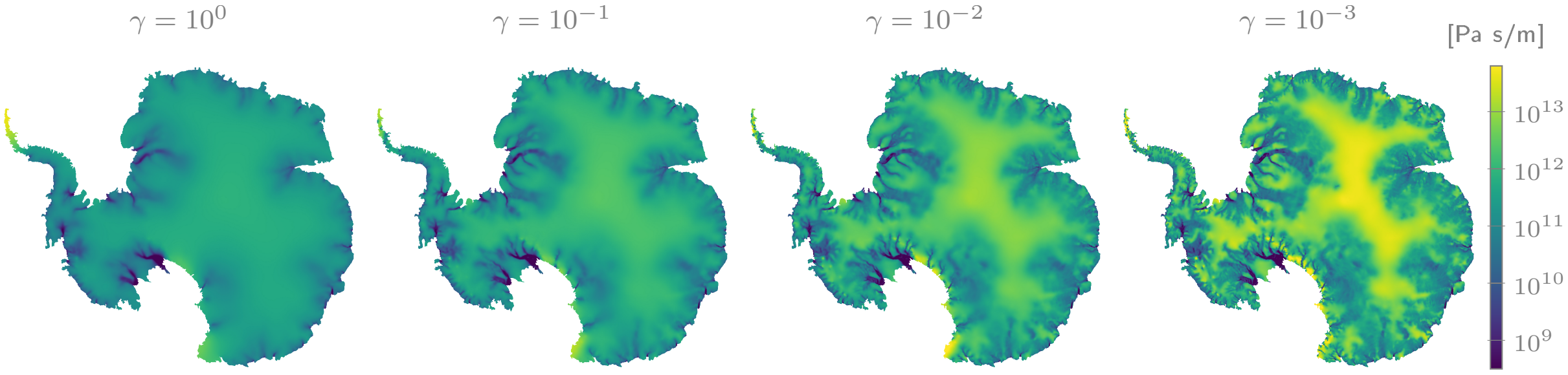

\begin{figure}[ht]
    \centering
    \input{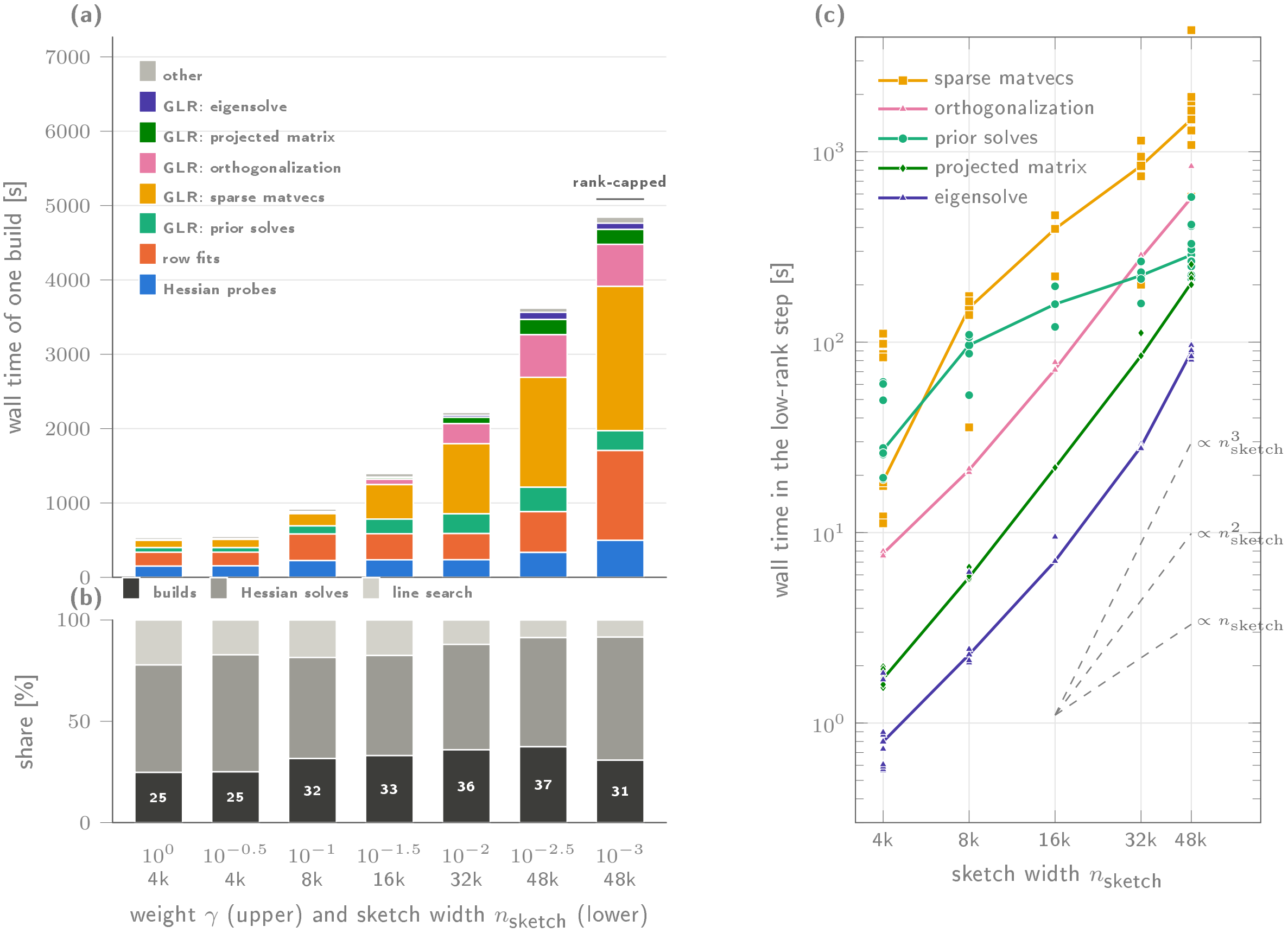}
    \caption{Preconditioner build costs. The build increases probes in the sequence $10,25,40,55,\dots$, and sketch widths in the sequence $4$k, $8$k, $\dots$, $\nsketch$. The probes, sparse matvec, prior solve, orthogonalization, and projected matrix steps are updated incrementally, and the row fits and eigensolve are repeated from scratch. Reported times are cumulative over all levels in the sequences. (a) Wall time cost (in seconds) for each component of the build, one build per regularization parameter $\gamma \in \{10^0,10^{-0.5}, \dots, 10^{-3}\}$.  (b) Percentage breakdown of each Newton run's wall time into preconditioner builds, Hessian solves, and line search (including computation of the gradient). (c) Wall time cost for each component of the build's GLR phase, against its final sketch width $\nsketch$. Results are shown for all builds across the Newton solves for all seven $\gamma$, with each dot representing one build.}
    \label{fig:build_cost}
\end{figure}

\begin{figure}[ht]
    \centering
\providecommand{\lcfigwidth}{0.5\linewidth}%
\begin{tikzpicture}
\begin{axis}[scale only axis, width=\lcfigwidth, height=0.72*\lcfigwidth, xmode=log, ymode=log, xlabel={regularization term $\Jregdisc$}, ylabel={misfit $\Jmisdisc$}, ylabel near ticks, xlabel near ticks, every axis label/.append style={font=\footnotesize}, tick label style={font=\scriptsize}, ytick={1500,2000,3000,4000,5000}, yticklabels={$1.5{\cdot}10^{3}$,$2{\cdot}10^{3}$,$3{\cdot}10^{3}$,$4{\cdot}10^{3}$,$5{\cdot}10^{3}$}, title style={font=\footnotesize}, grid=major, major grid style={black!12}, enlarge x limits=0.06, ymin=1072.38, ymax=5190.23, legend style={font=\scriptsize, draw=none, at={(0.98,0.98)}, anchor=north east, cells={anchor=west}}]
\addplot[black, line width=0.8pt, mark=*, mark size=1.4pt] coordinates {(2311.37,4718.39) (4963.41,3231.58) (9924.24,2350.53) (18891.3,1848.75) (34440.2,1571.45) (60779.3,1423.59) (107953,1340.47)};
\addlegendentry{the seven weights $\gamma$}
\addplot[only marks, mark=square, mark size=3.4pt, mark options={draw=black, line width=0.7pt}] coordinates {(2311.37,4718.39) (9924.24,2350.53) (34440.2,1571.45) (107953,1340.47)};
\addlegendentry{shown as maps}
\addplot[only marks, mark=star, mark size=5pt, mark options={draw=red!80!black, line width=1pt}] coordinates {(34440.2,1571.45)};
\addlegendentry{maximum turning angle}
\node[font=\scriptsize, anchor=south west, xshift=1pt, inner sep=2pt] at (axis cs:2311.37,4718.39) {$10^{0}$};
\node[font=\scriptsize, anchor=south west, xshift=1pt, inner sep=2pt] at (axis cs:4963.41,3231.58) {$10^{-0.5}$};
\node[font=\scriptsize, anchor=south west, xshift=1pt, inner sep=2pt] at (axis cs:9924.24,2350.53) {$10^{-1}$};
\node[font=\scriptsize, anchor=south west, xshift=1pt, inner sep=2pt] at (axis cs:18891.3,1848.75) {$10^{-1.5}$};
\node[font=\scriptsize, anchor=north, yshift=-5pt, inner sep=2pt] at (axis cs:34440.2,1571.45) {$10^{-2}$};
\node[font=\scriptsize, anchor=south west, xshift=1pt, inner sep=2pt] at (axis cs:60779.3,1423.59) {$10^{-2.5}$};
\node[font=\scriptsize, anchor=north east, yshift=-3pt, inner sep=2pt] at (axis cs:107953,1340.47) {$10^{-3}$};
\end{axis}
\end{tikzpicture}%
    \caption{The L-curve. Misfit term $\Jmisdisc$ vs. regularization term $\Jregdisc$ at the MAP points for $\gamma \in \{10^{0},10^{-0.5},\dots, 10^{-3}\}$. The L-curve chosen value $\gamma=10^{-2}$ is marked with a red star. This node maximizes the turning angle on the piecewise linear log-log curve.}
    \label{fig:lcurve_paper}
\end{figure}
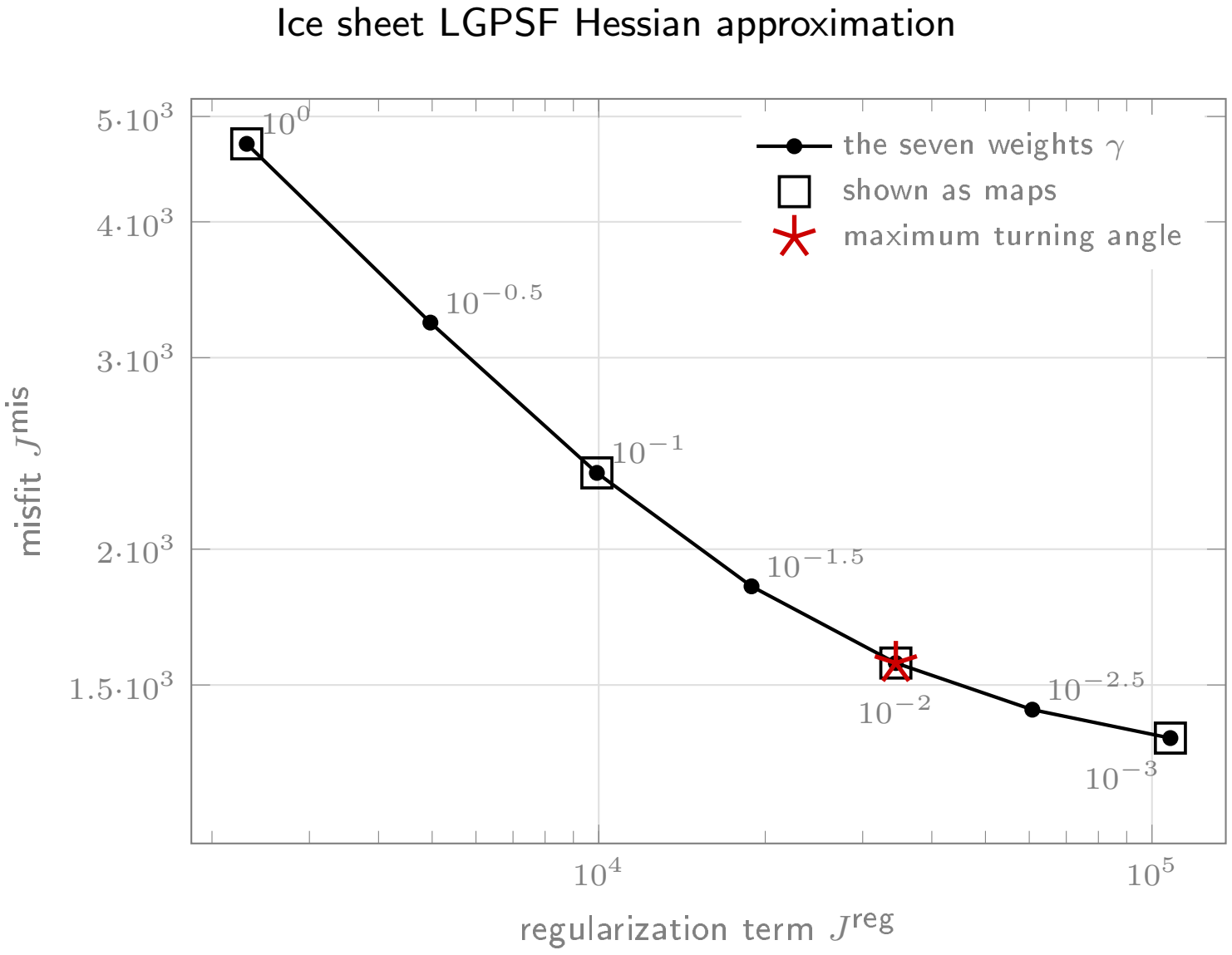

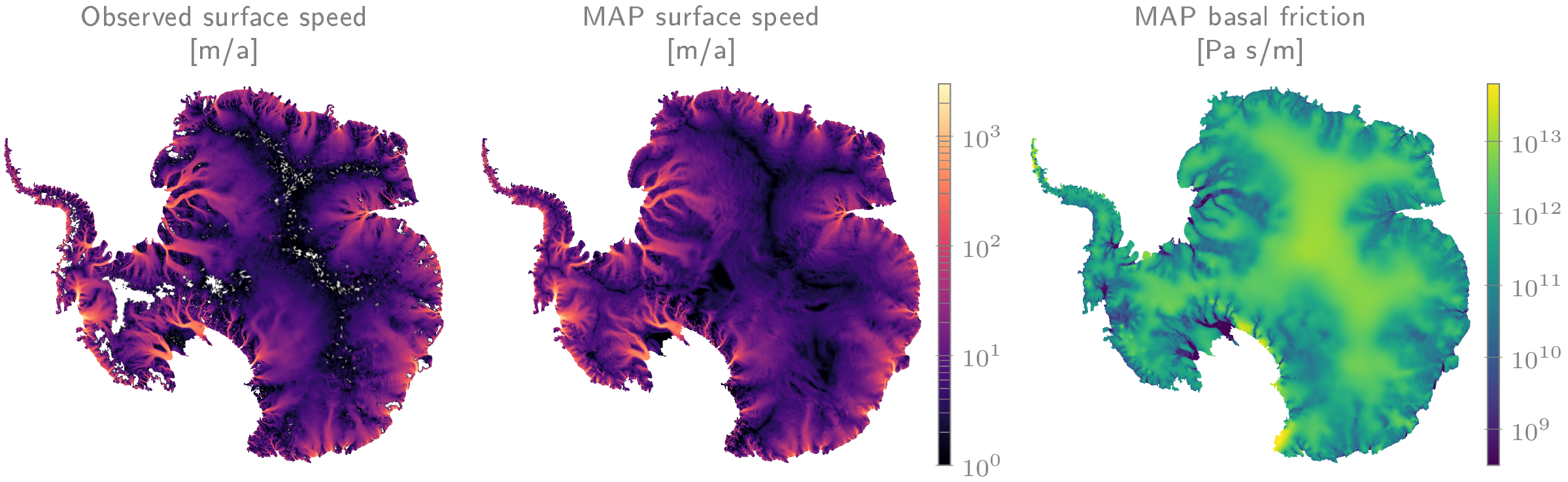
\begin{figure}[ht]
    \centering
\providecommand{\mapfigwidth}{\linewidth}\providecommand{\mapfigdir}{}%
\begin{tikzpicture}
\pgfplotsset{colormap={lgaspeed}{rgb=(0.0015,0.0005,0.0139) rgb=(0.0137,0.0118,0.0687) rgb=(0.0396,0.0311,0.1335) rgb=(0.0743,0.0520,0.2027) rgb=(0.1131,0.0655,0.2768) rgb=(0.1590,0.0684,0.3527) rgb=(0.2117,0.0620,0.4186) rgb=(0.2654,0.0602,0.4618) rgb=(0.3167,0.0717,0.4854) rgb=(0.3660,0.0903,0.4980) rgb=(0.4147,0.1104,0.5047) rgb=(0.4635,0.1299,0.5077) rgb=(0.5128,0.1482,0.5076) rgb=(0.5629,0.1654,0.5047) rgb=(0.6136,0.1818,0.4985) rgb=(0.6649,0.1981,0.4888) rgb=(0.7164,0.2150,0.4753) rgb=(0.7674,0.2337,0.4578) rgb=(0.8169,0.2559,0.4365) rgb=(0.8633,0.2837,0.4124) rgb=(0.9043,0.3196,0.3881) rgb=(0.9372,0.3649,0.3686) rgb=(0.9609,0.4183,0.3596) rgb=(0.9767,0.4762,0.3645) rgb=(0.9867,0.5356,0.3822) rgb=(0.9928,0.5949,0.4103) rgb=(0.9961,0.6537,0.4462) rgb=(0.9973,0.7118,0.4882) rgb=(0.9969,0.7696,0.5349) rgb=(0.9951,0.8271,0.5857) rgb=(0.9924,0.8843,0.6401) rgb=(0.9894,0.9415,0.6975) rgb=(0.9871,0.9914,0.7495)}}
\pgfplotsset{colormap={lgadrag}{rgb=(0.2670,0.0049,0.3294) rgb=(0.2770,0.0503,0.3757) rgb=(0.2823,0.0950,0.4173) rgb=(0.2829,0.1359,0.4534) rgb=(0.2788,0.1755,0.4834) rgb=(0.2706,0.2141,0.5071) rgb=(0.2590,0.2515,0.5247) rgb=(0.2450,0.2877,0.5373) rgb=(0.2297,0.3224,0.5457) rgb=(0.2143,0.3556,0.5512) rgb=(0.1994,0.3876,0.5546) rgb=(0.1856,0.4186,0.5568) rgb=(0.1727,0.4488,0.5579) rgb=(0.1607,0.4785,0.5581) rgb=(0.1490,0.5081,0.5573) rgb=(0.1378,0.5375,0.5549) rgb=(0.1276,0.5669,0.5506) rgb=(0.1206,0.5964,0.5436) rgb=(0.1206,0.6258,0.5335) rgb=(0.1323,0.6550,0.5197) rgb=(0.1579,0.6838,0.5017) rgb=(0.1966,0.7118,0.4792) rgb=(0.2461,0.7389,0.4520) rgb=(0.3041,0.7647,0.4199) rgb=(0.3692,0.7889,0.3829) rgb=(0.4401,0.8111,0.3410) rgb=(0.5160,0.8312,0.2943) rgb=(0.5958,0.8487,0.2433) rgb=(0.6785,0.8637,0.1895) rgb=(0.7624,0.8764,0.1371) rgb=(0.8456,0.8873,0.0997) rgb=(0.9261,0.8973,0.1041) rgb=(0.9932,0.9062,0.1439)}}
\pgfmathsetlengthmacro{\mapfiggap}{0.02*\mapfigwidth}
\pgfmathsetlengthmacro{\mapfigbar}{30pt}
\pgfmathsetlengthmacro{\mapfigpanel}{(\mapfigwidth - \mapfiggap - 2*\mapfigbar - 15pt) / 3}
\begin{axis}[name=obs, scale only axis, width=\mapfigpanel, axis equal image, hide axis, xmin=-2475.4, xmax=2586.6, ymin=-2156.9, ymax=2183.8, title style={font=\footnotesize, align=center, yshift=-4pt}, title={Observed surface speed\\ {[m/a]}}]
\addplot graphics[xmin=-2475.4, xmax=2586.6, ymin=-2156.9, ymax=2183.8] {\mapfigdir map_paper_obs.png};
\end{axis}
\begin{axis}[name=model, at={(obs.south east)}, anchor=south west, xshift=\mapfiggap, scale only axis, width=\mapfigpanel, axis equal image, hide axis, xmin=-2475.4, xmax=2586.6, ymin=-2156.9, ymax=2183.8, title style={font=\footnotesize, align=center, yshift=-4pt}, title={MAP surface speed\\ {[m/a]}}, colormap name=lgaspeed, point meta min=0.000000, point meta max=3.477121, colorbar, colorbar style={width=0.12cm, xshift=-0.15cm, tick label style={font=\scriptsize}, ytick={0,1,2,3}, yticklabels={$10^{0}$,$10^{1}$,$10^{2}$,$10^{3}$}, minor ytick={0.30103,0.47712,0.60206,0.69897,0.77815,0.84510,0.90309,0.95424,1.30103,1.47712,1.60206,1.69897,1.77815,1.84510,1.90309,1.95424,2.30103,2.47712,2.60206,2.69897,2.77815,2.84510,2.90309,2.95424,3.30103}}]
\addplot graphics[xmin=-2475.4, xmax=2586.6, ymin=-2156.9, ymax=2183.8] {\mapfigdir map_paper_model.png};
\end{axis}
\begin{axis}[name=friction, at={(model.south east)}, anchor=south west, xshift=\mapfigbar, scale only axis, width=\mapfigpanel, axis equal image, hide axis, xmin=-2475.4, xmax=2586.6, ymin=-2156.9, ymax=2183.8, title style={font=\footnotesize, align=center, yshift=-4pt}, title={MAP basal friction\\ {[Pa s/m]}}, colormap name=lgadrag, point meta min=8.5000, point meta max=13.8000, colorbar, colorbar style={width=0.12cm, xshift=-0.15cm, tick label style={font=\scriptsize}, ytick={9,10,11,12,13}, yticklabels={$10^{9}$,$10^{10}$,$10^{11}$,$10^{12}$,$10^{13}$}, minor ytick={}}]
\addplot graphics[xmin=-2475.4, xmax=2586.6, ymin=-2156.9, ymax=2183.8] {\mapfigdir map_paper_beta.png};
\end{axis}
\end{tikzpicture}%
    \caption{Left: observed surface speed. Nodes without data left blank. Center: Predicted surface speed based on the $\gamma = 10^{-2}$ MAP estimate. Right:
    The converged $\gamma = 10^{-2}$ MAP basal friction coefficient.}
    \label{fig:map_paper}
\end{figure}

We compute the MAP basal friction for all $\gamma\in\{10^{0}, 10^{-0.5}, 10^{-1}, \dots, 10^{-3}\}$ using our LGPSF method, cold-started from a spatially uniform constant value. Table~\ref{tab:reg_sweep_paper} shows diagnostics for these runs, Figure~\ref{fig:reg_maps_paper} shows the solutions for select $\gamma$, and Figure~\ref{fig:build_cost} breaks down the runtime costs. We select $\gamma=10^{-2}$ for the remaining numerical experiments because it is the maximum turning angle node in the resulting piecewise linear log-log L-curve (Figure~\ref{fig:lcurve_paper}). Figure~\ref{fig:map_paper} shows the observed surface speed, alongside the $\gamma=10^{-2}$ MAP surface speed and MAP basal friction.

In Table~\ref{tab:reg_sweep_paper}, we observe that from $\gamma=10^{0}$ to $\gamma=10^{-2.5}$, the GLR rank increases from $900$ to $28{,}133$, while the average number of Hessian probes per build stays flat around $30$--$45$ ($60$--$90$ loose tolerance Stokes solves). At $\gamma=10^{-2}$, one conventional low rank approximation near the MAP would require at least its rank of $15{,}721$ in Hessian applies, while LGPSF needs $150$ total for all four builds end-to-end. The required number of probes for LGPSF increases at $10^{-3}$ because the increased roughness of the basal friction increases the complexity of the impulse responses. Nevertheless, the number of probes remains comparatively small: $480$ cumulative Hessian applies over 7 builds at a final GLR rank of at least $43{,}908$. The wall time and number of Newton iterations grows from $20$ iterations in $1.7$ hours at $\gamma=10^{0}$ to $37$ iterations in $8.9$ hours at $\gamma=10^{-2.5}$, then jumps to $89$ iterations in $26.3$ hours at the smallest regularization $\gamma=10^{-3}$. The average number of CG iterations per Newton iteration grows but remains small, from $3.7$ at $\gamma=10^0$ to $15.6$ at $\gamma=10^{-3}$.

From Figure~\ref{fig:build_cost}, we observe that the cost of probes remains small across all regularization parameters and ranks, while the cost of builds grows. The most significant source of growth is the large number of sparse matrix-vector products required while converting the sparse Hessian approximation to low rank format. This is primarily due to load imbalance caused by large ellipsoids in densely meshed regions near the coast. This motivates future research into using alternative compressed matrix formats, such as hierarchical matrices or block low rank matrices, for even larger or higher rank problems. The breakdown of Newton run times shows that the proportion of each Newton run spent in builds remains stable across $\gamma$, ranging from $25\%$--$37\%$. This is evidence of the ``ski-rental'' rebuild strategy, which tries to balance build time against the rest of the costs in the Newton step, working as intended.

\begin{table}[h]
    \centering\footnotesize
    \caption{Regularization sweep. One LGPSF Newton solve for each $\gamma$ in the L-curve (Figure~\ref{fig:lcurve_paper}), each one cold started from a constant medium. Newton, CG, Stokes, builds, and wall are cumulative over each run. ``Stokes'' counts linearized Stokes solves outside of preconditioner builds, and ``(in builds)'' counts solves within builds. GLR rank is the rank of the LGPSF misfit Hessian approximation at the converged MAP. For $\gamma=10^{-3}$, the GLR rank is annotated with a superscript `${}^*$' to indicate that the condition GLR rank $< 0.7$ sketch size was not met. Wall is the total run time in hours.}
    {\setlength{\tabcolsep}{4pt}\begin{tabular}{@{}l r r r r r r r r@{}}
$\gamma$ & Newton & CG & \shortstack{Stokes\\(in builds)} & builds & \shortstack{GLR rank\\/ sketch size} & wall [h] & $\Jmisdisc$ & $\Jregdisc$ \\ \hline
$10^{0}$ & 20 & 74 & 788 (240) & 4 & 900 / 4000 & 1.7 & $4.72{\times}10^{3}$ & $2.31{\times}10^{3}$ \\
$10^{-0.5}$ & 21 & 84 & 721 (270) & 4 & 1976 / 4000 & 1.9 & $3.23{\times}10^{3}$ & $4.96{\times}10^{3}$ \\
$10^{-1}$ & 19 & 98 & 877 (330) & 5 & 4172 / 8000 & 2.4 & $2.35{\times}10^{3}$ & $9.92{\times}10^{3}$ \\
$10^{-1.5}$ & 23 & 146 & 1152 (330) & 4 & 8300 / 16000 & 3.4 & $1.85{\times}10^{3}$ & $1.89{\times}10^{4}$ \\
$10^{-2}$ & 35 & 275 & 1640 (300) & 4 & 15721 / 32000 & 5.7 & $1.57{\times}10^{3}$ & $3.44{\times}10^{4}$ \\
$10^{-2.5}$ & 37 & 413 & 2068 (360) & 4 & 28133 / 48000 & 8.9 & $1.42{\times}10^{3}$ & $6.08{\times}10^{4}$ \\
$10^{-3}$ & 89 & 1387 & 6647 (960) & 7 & 43908\textsuperscript{*} / 48000 & 26.3 & $1.34{\times}10^{3}$ & $1.08{\times}10^{5}$ \\
\end{tabular}}

    \label{tab:reg_sweep_paper}
\end{table}

\subsection{Newton runs with selected regularization parameter}
\label{subsec:convergence_comparison}

\begin{figure}[ht]
    \centering
    \input{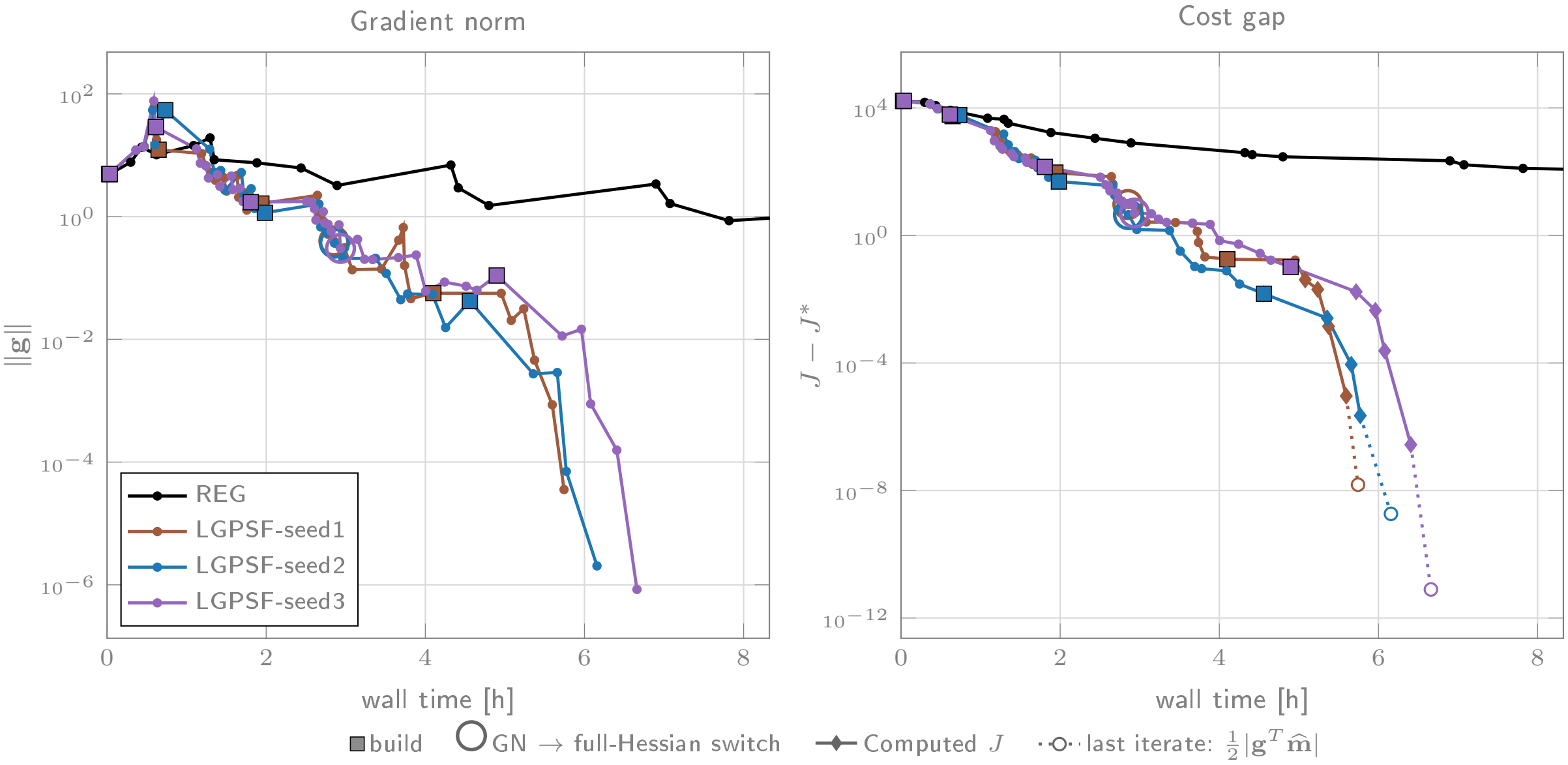}
    \caption{Newton solve timing using LGPSF preconditioning with three different random seeds, and regularization preconditioning. Left: reduction in the gradient vs. wall time. Right: cost gap $\Jitalic-\Jitalic^*$ vs. wall time. In all LGPSF Newton iterations except for the last one, the cost gap is estimated using the converged value from LGPSF-seed2 run as $\Jitalic^*$. For the last iterate of the three LGPSF runs (small open circles), we report the estimate $\Jitalic-\Jitalic^* \approx \frac{1}{2}|\mathbf{g}^T \mvechat|$, where $\mvechat$ is the Newton step. Squares mark preconditioner builds, and large open circles mark the switch from Gauss-Newton to full Newton. The regularization preconditioning run ran for 48 hours and did not converge. Its final completed iterate at 44.6 hours had $\|\mathbf{g}\| = 0.12$ and $\Jitalic - \Jitalic^* = 26$. Breakdown of the wall clock time for these runs is shown in Table~\ref{tab:wall_breakdown}. Detailed convergence diagnostics for the seed2 and REG runs are shown in Table~\ref{tab:newton_convergence_table}.}
    \label{fig:wall_convergence}
\end{figure}

For the L-curve selected $\gamma=10^{-2}$, we compare optimization using LGPSF preconditioning to optimization using conventional regularization preconditioning. We also compare repeats of the LGPSF runs using three different random seeds for the probes. The LGPSF runs converged to tolerance $\|\mathbf{g}\| < 10^{-5}\|\mathbf{g}_0\|$ in $5.7$, $6.2$, and $6.7$ hours. The regularization preconditioned run did not converge within its 48 hour computational budget. Its last completed iterate, at $44.6$ hours, reached $\|\mathbf{g}\| = 2.4 \times 10^{-2}\|\mathbf{g}_0\|$.
Figure~\ref{fig:wall_convergence} plots convergence against wall time, Table~\ref{tab:run_summary} shows wall time, Newton iterations, total CG counts, and final relative gradient norms for each run, and Table~\ref{tab:wall_breakdown} breaks down the wall time for each run into its components. Table~\ref{tab:newton_convergence_table} gives iteration-by-iteration diagnostics for the regularization preconditioned run and the median wall time LGPSF run.

\begin{table}[h]
    \centering\footnotesize
    \caption{Wall time in hours, number of Newton iterations, total number of CG iterations, and final relative gradient norm for the $\gamma=10^{-2}$ runs. REG did not converge within its 48 h budget; numbers shown correspond to its last completed iterate. See also: Figure~\ref{fig:wall_convergence}.
    }
    \begin{tabular}{@{}l r r r c@{}}
\hline
 & wall [h] & Newton & CG & $\|\mathbf{g}\|/\|\mathbf{g}_0\|$ \\
\hline
LGPSF, seed 1 & 5.7 & 35 & 275 & 7.2\text{e}$-$6 \\
LGPSF, seed 2 & 6.2 & 30 & 314 & 4.1\text{e}$-$7 \\
LGPSF, seed 3 & 6.7 & 40 & 332 & 1.7\text{e}$-$7 \\
REG & 44.6 & 35 & 3,323 & 2.4\text{e}$-$2 \\
\hline
\end{tabular}

    \label{tab:run_summary}
\end{table}

\begin{table}[p]
    \caption{Inexact Newton-CG convergence for LGPSF and regularization Hessian preconditioning.
    \#CG: the number of CG iterations per Hessian solve. \#Stokes: the number of linearized Stokes solves per iteration, including those within the nonlinear forward solves and the gradient computation. 
    Solves for Hessian probes are performed to a much looser tolerance and are indicated in parentheses. In the wall time column, preconditioner build time is reported separately and indicated in parentheses. 
    $^*$: the CG solve stopped because it reached the $300$ iteration limit. $^\dagger$: the solve stopped due to negative curvature. $^\ddagger$: the solve was stopped by the rebuild rule. Horizontal dashed line: the switch from Gauss-Newton to full Newton. Krylov: the total number of Krylov iterations within linearized Stokes solves across the entire run. LGPSF converged to tolerance $||\mathbf{g}|| < 10^{-5}||\mathbf{g}_0||$ in 6.2 hours. Regularization preconditioning did not converge within its 48 hour budget.}
    {\scriptsize
        \begin{center}
            \begingroup
            \setlength{\tabcolsep}{3pt}
            \renewcommand{\arraystretch}{1.1}
            \begin{tabular}{c| r r r c r | r r r c r }
 & \multicolumn{5}{c|}{LGPSF} & \multicolumn{5}{c}{REG} \\
\hline
Iter & wall [s] & \#CG & \#Stokes & $\|\mathbf{g}\|$ & $\Jitalic$ & wall [s] & \#CG & \#Stokes & $\|\mathbf{g}\|$ & $\Jitalic$ \\
\hline
0 & 307 (952) & 1 & 110 (60) & 4.9\text{e}+0 & 18567 & 1,020 & 13 & 102 & 4.9\text{e}+0 & 18567 \\
1 & 342 & 6 & 51 & 1.2\text{e}+1 & 15301 & 498 & 8 & 43 & 7.7\text{e}+0 & 16934 \\
2 & 400 & 8 & 38 & 1.4\text{e}+1 & 11349 & 668 & 15 & 60 & 1.4\text{e}+1 & 13760 \\
3 & 103 & 2 & 11 & 5.4\text{e}+1 & 8843.99 & 1,678 & 36 & 103 & 1.0\text{e}+1 & 10341 \\
4 & 466 & 10$^\ddagger$ & 38 & 1.5\text{e}+1 & 7896.10 & 744 & 15 & 39 & 1.4\text{e}+1 & 6681.18 \\
5 & 103 (1,907) & 1 & 16 (90) & 5.4\text{e}+1 & 7870.89 & 190 & 3 & 13 & 1.9\text{e}+1 & 6332.55 \\
6 & 210 & 4 & 26 & 1.3\text{e}+1 & 3430.80 & 1,930 & 40 & 96 & 8.5\text{e}+0 & 5236.80 \\
7 & 288 & 6 & 26 & 5.3\text{e}+0 & 2611.69 & 1,996 & 42 & 97 & 7.5\text{e}+0 & 3610.02 \\
8 & 195 & 4 & 21 & 5.6\text{e}+0 & 2344.69 & 1,630 & 34 & 79 & 6.2\text{e}+0 & 3037.73 \\
9 & 741 & 17 & 50 & 2.7\text{e}+0 & 2173.89 & 5,149 & 104 & 223 & 3.2\text{e}+0 & 2715.49 \\
10 & 111 & 2 & 10 & 5.2\text{e}+0 & 2144.74 & 333 & 6 & 19 & 6.9\text{e}+0 & 2310.36 \\
11 & 334 & 7 & 30 & 2.3\text{e}+0 & 2047.90 & 1,388 & 27 & 60 & 2.9\text{e}+0 & 2258.18 \\
12 & 154 & 3 & 14 & 2.9\text{e}+0 & 2028.69 & 7,558 & 150 & 313 & 1.5\text{e}+0 & 2209.45 \\
13 & 468 & 10$^\ddagger$ & 38 & 1.4\text{e}+0 & 1982.79 & 635 & 12 & 35 & 3.4\text{e}+0 & 2135.96 \\
14 & 147 (2,298) & 2 & 20 (120) & 1.2\text{e}+0 & 1965.08 & 2,674 & 53 & 118 & 1.6\text{e}+0 & 2080.87 \\
15 & 81 & 1 & 11 & 1.6\text{e}+0 & 1951.86 & 9,672 & 194 & 398 & 8.6\text{e}$-$1 & 2043.06 \\
16 & 284 & 5 & 27 & 6.8\text{e}$-$1 & 1934.02 & 754 & 15 & 36 & 1.4\text{e}+0 & 2010.73 \\
17 & 337 & 6 & 33 & 5.5\text{e}$-$1 & 1922.33 & 9,166 & 183 & 381 & 7.3\text{e}$-$1 & 2002.89 \\
\cdashline{2-6}
\cdashline{7-11}
\rule{0pt}{2.6ex}18 & 379 & 8 & 27 & 3.7\text{e}$-$1 & 1920.35 & 3,825 & 72$^\dagger$ & 219 & 3.9\text{e}$-$1 & 1986.30 \\
19 & 1,481 & 33$^\dagger$ & 147 & 2.1\text{e}$-$1 & 1917.40 & 5,992 & 112$^\dagger$ & 318 & 6.6\text{e}$-$1 & 1984.97 \\
20 & 481 & 11 & 28 & 2.1\text{e}$-$1 & 1917.29 & 313 & 6 & 18 & 1.2\text{e}+0 & 1983.38 \\
21 & 655 & 15 & 36 & 1.2\text{e}$-$1 & 1916.18 & 2,677 & 55 & 116 & 6.7\text{e}$-$1 & 1978.37 \\
22 & 314 & 7$^\dagger$ & 24 & 4.4\text{e}$-$2 & 1915.96 & 12,611 & 236$^\dagger$ & 648 & 3.1\text{e}$-$1 & 1973.49 \\
23 & 1,125 & 27$^\dagger$ & 103 & 5.5\text{e}$-$2 & 1915.94 & 11,531 & 222$^\dagger$ & 591 & 3.1\text{e}$-$1 & 1969.74 \\
24 & 592 & 15 & 35 & 5.4\text{e}$-$2 & 1915.93 & 10,341 & 212$^\dagger$ & 556 & 3.2\text{e}$-$1 & 1967.09 \\
25 & 1,100 & 28$^\ddagger$ & 61 & 1.6\text{e}$-$2 & 1915.88 & 11,945 & 249$^\dagger$ & 618 & 3.3\text{e}$-$1 & 1965.28 \\
26 & 181 (2,686) & 4 & 12 (90) & 4.2\text{e}$-$2 & 1915.87 & 13,164 & 300$^*$ & 613 & 3.3\text{e}$-$1 & 1963.75 \\
27 & 1,086 & 27 & 58 & 2.7\text{e}$-$3 & 1915.86 & 10,525 & 240$^\dagger$ & 634 & 2.1\text{e}$-$1 & 1960.50 \\
28 & 407 & 10 & 24 & 2.9\text{e}$-$3 & 1915.85 & 11,079 & 251$^\dagger$ & 679 & 2.1\text{e}$-$1 & 1960.05 \\
29 & 1,388 & 34 & 72 & 7.1\text{e}$-$5 & 1915.85 & 3,031 & 66$^\dagger$ & 245 & 2.4\text{e}$-$1 & 1959.09 \\
30 &  &  &  & 2.0\text{e}$-$6 & 1915.85 & 3,617 & 76$^\dagger$ & 233 & 4.5\text{e}$-$1 & 1954.18 \\
31 & --- & --- & --- & --- & --- & 672 & 15 & 35 & 6.9\text{e}$-$1 & 1951.38 \\
32 & --- & --- & --- & --- & --- & 4,364 & 97$^\dagger$ & 348 & 2.7\text{e}$-$1 & 1947.52 \\
33 & --- & --- & --- & --- & --- & 5,279 & 120$^\dagger$ & 322 & 2.9\text{e}$-$1 & 1945.85 \\
34 & --- & --- & --- & --- & --- & 1,881 & 44 & 94 & 3.7\text{e}$-$1 & 1944.22 \\
35 & --- & --- & --- & --- & --- & \multicolumn{3}{c}{(cut)} & 1.2\text{e}$-$1 & 1941.45 \\
\hline
Total &  & 314 & 1557 (360) & & &  & 3323 & 8502 & & \\
Krylov & \multicolumn{5}{c|}{214,735} & \multicolumn{5}{c}{2,569,532} \\
Wall & \multicolumn{5}{c|}{6.2 h} & \multicolumn{5}{c}{\shortstack{48 h budget, unconverged\\(44.6 h to the last iterate)}} \\
\end{tabular}

            \endgroup
        \end{center}
    }
    \label{tab:newton_convergence_table}
\end{table}

\begin{table}[h]
    \centering
    \caption{Breakdown of wall clock time for the runs of Figure~\ref{fig:wall_convergence}.}
    \footnotesize{\setlength{\tabcolsep}{4pt}\begin{tabular}{@{}l r r r r@{}}
\hline
 & LGPSF-seed1 & LGPSF-seed2 & LGPSF-seed3 & REG \\
\hline
build: Hessian probes & 0.2 h (4\%) & 0.3 h (4\%) & 0.2 h (3\%) & --- \\
build: LG-PSF row fits & 0.3 h (5\%) & 0.4 h (6\%) & 0.3 h (4\%) & --- \\
build: GLR stage & 1.1 h (19\%) & 1.0 h (17\%) & 1.2 h (19\%) & --- \\
build: rest & 0.5 h (8\%) & 0.5 h (8\%) & 0.5 h (7\%) & --- \\
Newton solves & 3.0 h (52\%) & 3.4 h (56\%) & 3.7 h (55\%) & 43.2 h (97\%) \\
line search + gradient & 0.7 h (12\%) & 0.5 h (8\%) & 0.8 h (12\%) & 1.4 h (3\%) \\
other & 0.0 h (0\%) & 0.0 h (1\%) & 0.0 h (1\%) & 0.0 h (0\%) \\
\hline
builds & 4 & 4 & 4 & 0 \\
total & 5.7 h & 6.2 h & 6.7 h & 44.6 h (budget) \\
\hline
\end{tabular}}

    \label{tab:wall_breakdown}
\end{table}

Although the regularization preconditioned run was unable to converge due to computational budget, we can draw some comparisons to reported numbers for the regularization preconditioned run in \cite[Section 4.5]{IsaacPetraStadlerEtAl15}. 
There, 213 Newton iterations and an average of 239 CG iterations per Newton iteration were required. Here the LGPSF run which took the median wall time (and the median number of total CG iterations) required 30 Newton iterations and an average of 10 CG iterations per Newton. Our runs here are not directly comparable to the run in \cite[Section 4.5]{IsaacPetraStadlerEtAl15}, but the problem here is harder: we use a finer mesh (M40 with 1.2M basal degrees of freedom vs. M75 with 400K), a tighter convergence tolerance ($10^{-5}$ vs. $10^{-3}$), and weaker regularization (Laplacian with estimated preconditioned misfit Hessian rank $15{,}000$ vs. bi-Laplacian with rank $4{,}000$).

\subsection{LGPSF fits at optimal basal friction}
\label{subsec:lgpsf_accuracy}

\begin{figure}[ht]
    \centering
    \input{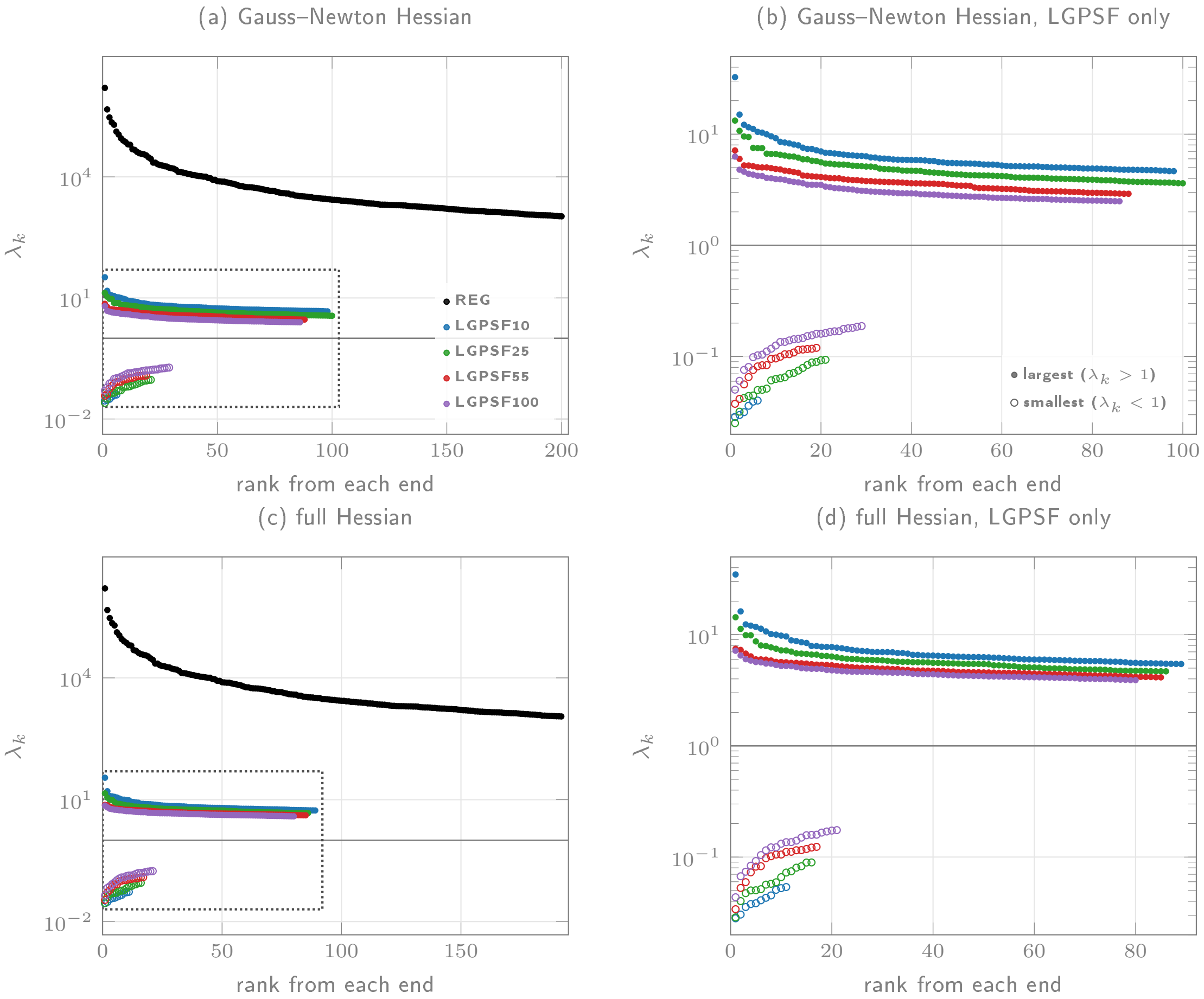}
    \caption{
    Smallest and largest eigenvalues of the preconditioned Hessian $\widetilde{\mathbf{H}}^{-1}\mathbf{H}$ at
    the $\gamma = 10^{-2}$ MAP. We show the Gauss-Newton Hessian (top), and the full Hessian (bottom). On the left we show results for regularization preconditioning and the LGPSF preconditioners built from $10,25,55$ and $100$ probes. The right is a zoomed in version of the LGPSF preconditioned spectra, corresponding to the dotted regions on the left.
    }
    \label{fig:spectra}
\end{figure}

In this section, we compare the quality of the LGPSF approximations at the MAP computed with $\gamma=10^{-2}$. Figure~\ref{fig:spectra} shows the largest and smallest eigenvalues of the Gauss-Newton and full Hessians under LGPSF and regularization preconditioning. The spectrum of the regularization preconditioned Hessian is spread out, whereas the spectrum of the LGPSF preconditioned Hessian is compressed much closer to one, with more probes yielding a more clustered spectrum.

\begin{figure}[ht]
    \centering
    \input{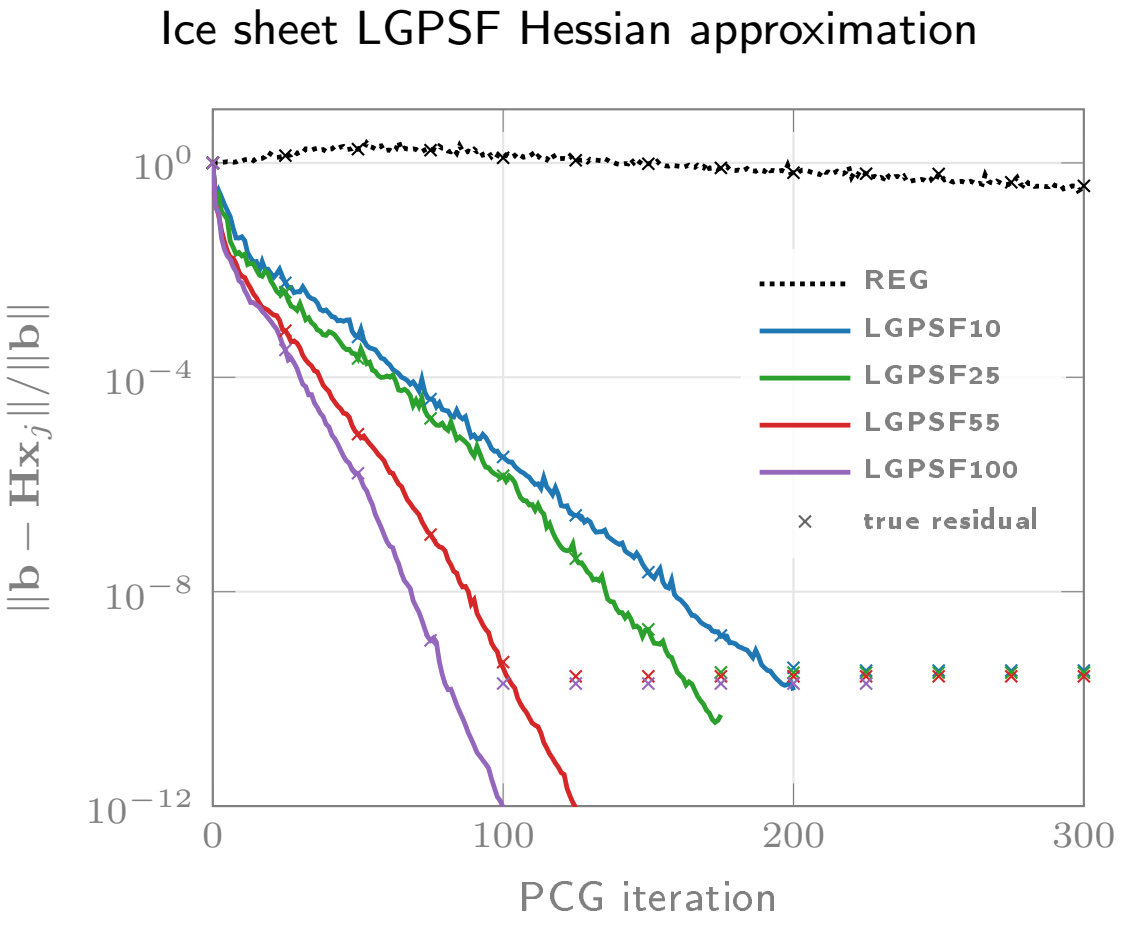}
    \caption{
    Preconditioned conjugate gradient (PCG) on $\mathbf{H}\mathbf{x} = \mathbf{b}$ using regularization preconditioning and LGPSF preconditioners built from $10,25,55$ and $100$ probes. Here $\mathbf{H}$ is the Gauss-Newton Hessian at the $\gamma=10^{-2}$ MAP, and~$\mathbf{b}$ is a random vector with independent and identically distributed (i.i.d.) entries drawn from a standard normal distribution. The lines show the recurrence residuals (which lose accuracy at the numerical floor) and the crosses show the true residual recomputed every 25 iterations. The same number of iterations (300) is used for all curves.
    }
    \label{fig:pcg}
\end{figure}

Figure~\ref{fig:pcg} shows the convergence of preconditioned conjugate gradient (CG) for the Hessian linear system with a random right hand side. Regularization preconditioning makes little progress within the 300 CG iteration cap, because the misfit Hessian at the MAP has extremely large rank~\cite{GhattasWillcox21,Alger19}. Computing this rank is beyond our computational budget, but the LGPSF approximation of the prior preconditioned misfit Hessian has rank roughly $15{,}000$ ($\gamma=10^{-2}$ row of Table~\ref{tab:reg_sweep_paper}). With LGPSF preconditioning, CG converges rapidly, and more probes yields faster convergence rates.

\begin{figure}[p]
    \centering
    \input{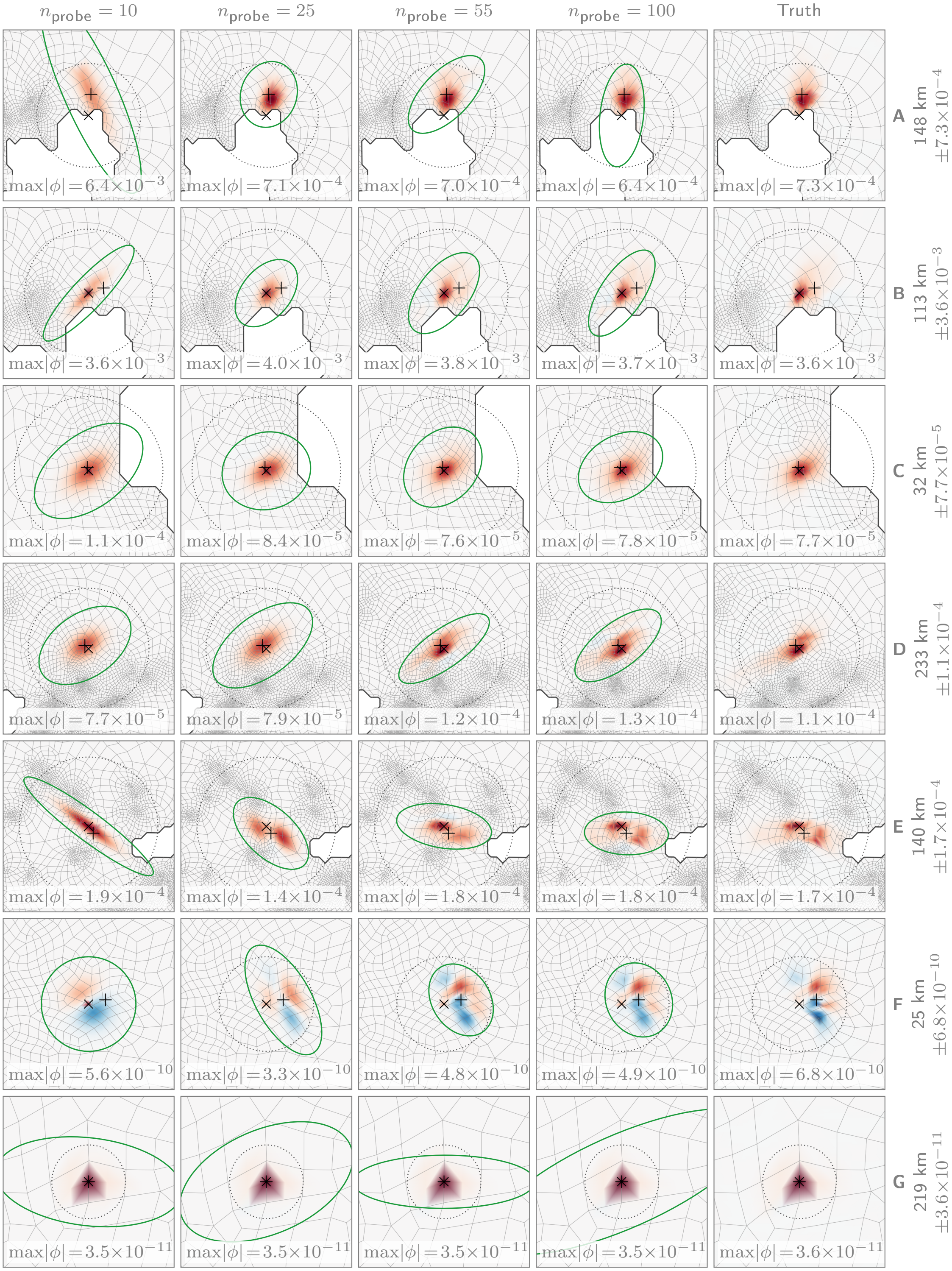}
    \caption{
    LGPSF row fits against true impulse responses for the locations shown in Figure~\ref{fig:meshes}. The first four columns show the LGPSF approximations using $10,25,55$, and $100$ probes, and the last column shows the true impulse response. The dashed circle is the window and its center is annotated by $\times$. The green ellipse is the $4\sigma$ final ellipse chosen by the fitting method. The mean of the a-priori surrogate ellipse is shown with the symbol $+$. In each panel, the color scale is normalized by $\max|\phi|$ over the nodes. 
    }
    \label{fig:gallery}
\end{figure}

Figure~\ref{fig:gallery} compares true and fitted impulse responses at the locations marked in Figure~\ref{fig:meshes}. Locations A and B (Pine Island glacier) are close together in a fast outflow region. Though spatially close, these impulse responses differ considerably in magnitude, width, and shift. This region is therefore poorly suited for methods that interpolate sampled impulse responses, since these methods typically expect nearby impulses to be shifted versions of one another. Row probing avoids this assumption by fitting each impulse separately. Locations C (east Antarctic coast), D (Slessor trunk), and E (Lambert shear margin) show increasingly complex impulse responses, from single mode to multi mode structure. At location F (Victoria Land, near the Ross ice shelf) the impulse response has negative lobes, which break moment methods that require positive impulse responses. At location G (slow interior) the impulse response is narrower than the local mesh spacing and looks like a spike. The spike term in LGPSF method handles such undermeshed regions. At all locations, fit accuracy improves with the number of probes, except for location G where the impulse is a spike and the spike term in the LGPSF approximation approximates it equally well at all probe counts.

Figure~\ref{fig:surrogate_widths} compares the widths predicted by the length-scale formula~\eqref{eq:lengthscale} and by the screened Poisson surrogate with the true widths, computed from the positive parts of Hessian impulse responses at the $\gamma=10^{-2}$ MAP. The impulse locations are 500 nodes drawn uniformly at random from the M40 mesh; we omit 22 with zero response and 4 where the surrogate is degenerate. The width is the geometric mean of the two standard deviations, which is $\ell$ for the formula. The surrogate is most beneficial for the impulse responses with the highest energy (squared norm), which matter most to the Hessian. For the 66 responses with more than $1\%$ of the average energy, the ratio of predicted to true width has median $0.94$ and interquartile range $0.68$ to $1.62$ for the formula, compared to $1.15$ and $0.99$ to $1.26$ for the surrogate. The surrogate is slightly biased, but much less scattered. Where $\ell$ exceeds $20$ ice thicknesses, as in most fast-flowing ice, the formula predicts widths that are typically three times too large, while the surrogate is typically within $20\%$. This is consistent with the smoothing described in Section~\ref{sec:screened_poisson}: the surrogate accounts for the stickier ice nearby, while the formula only sees the friction at the node. Where $\ell$ is below about two ice thicknesses, as in much of the slow-flowing ice, both predictions are too narrow. Almost half of the mesh nodes are of this type, but they contribute only about $0.2\%$ of the Hessian's energy.

\begin{figure}[t!]
    \centering
    \begin{minipage}{0.53\linewidth}\input{figures/surrogate_widths.tikz}\end{minipage}\hfill
    \begin{minipage}{0.45\linewidth}\scriptsize
\begin{tabular}{@{}r@{\;\;}r@{\;\;\;}r@{\;\;}l@{\;\;\;}r@{\;\;}l@{}}
\toprule
$\ell/\hice$ & energy & \multicolumn{2}{c}{formula / true} & \multicolumn{2}{c}{surrogate / true} \\
\midrule
$<1$ & 0.004\% & 0.11 & [0.04, 0.18] & 0.24 & [0.15, 0.32] \\
1--2 & 0.2\% & 0.37 & [0.32, 0.46] & 0.57 & [0.48, 0.69] \\
2--5 & 10\% & 0.59 & [0.52, 0.68] & 0.89 & [0.79, 1.01] \\
5--20 & 79\% & 0.92 & [0.76, 1.17] & 1.18 & [1.07, 1.31] \\
$>20$ & 11\% & 3.22 & [2.59, 4.28] & 1.18 & [0.95, 1.28] \\
\bottomrule
\end{tabular}
\end{minipage}
    \caption{Comparison of the predicted and true impulse response widths for the length-scale formula (left) and the screened Poisson surrogate (center). The region between the dashed lines corresponds to deviations from the truth by at most a factor of two. Color shows the impulse response energy in the Hilbert-Schmidt norm. The table on the right shows the median and quartiles of the ratio of predicted to true width, grouped in rows of the table by the ratio of the lengthscale $\ell$ to the ice thickness $\hice$. The energy column shows each group's share of the total Hessian energy, estimated from 100 held-out probes.}
    \label{fig:surrogate_widths}
\end{figure}

Table~\ref{tab:probe_sweep} compares fit quality for LGPSF refits at the $\gamma=10^{-2}$ MAP. One refit uses a different random seed for the probes to test stochastic variability. The other refit uses the same probes to test determinism. The qcE values vary by up to $0.017$ across seeds, and by $4 \times 10^{-6}$ for the same seed. Stochastic variability between seeds does not appreciably change the fit quality for the purposes of preconditioning. The same-seed difference, though small, means that runs are not bitwise reproducible. When runs are done in the distributed-memory parallel setting, numerical rounding changes the fits in a few low energy rows.

\begin{table}[h]
    \centering\footnotesize
    \caption{Re-fits of the LGPSF Hessian approximation at the $\gamma = 10^{-2}$ MAP. A$_1$ and A$_2$ use the same random probes, and B uses different random probes. Left: qcE computed from 50 held-out probes. Right: the number of nonzeros (nnz) of the fitted operator, in millions. The two runs with the same probes (A$_1$ vs. A$_2$) agree in qcE to $4 \times 10^{-6}$ and in nnz to $0.03\%$. In parallel the fit is not bitwise reproducible because numerical roundoff changes row fits in a few small energy rows. The runs with different probes (A$_1$ vs. B) change qcE by up to $0.017$ and nnz by
    up to $28\%$. Hold-one-out jackknife estimation gives qcE a standard error of about 1\% of its value at 50 probes. Additional digits are shown so that the minute differences between the A$_1$ and A$_2$ runs are visible.}
    \begin{tabular}{r|lll|rrr}
 & \multicolumn{3}{c|}{qcE} & \multicolumn{3}{c}{nnz [$10^6$]} \\
$\nprobe$ & A$_1$ & A$_2$ & B & A$_1$ & A$_2$ & B \\ \hline
10 & 0.449228 & 0.449228 & 0.466430 & 491.049 & 491.042 & 445.524 \\
25 & 0.285436 & 0.285432 & 0.291384 & 352.589 & 352.684 & 451.737 \\
55 & 0.172599 & 0.172599 & 0.180401 & 336.803 & 336.857 & 343.581 \\
100 & 0.124734 & 0.124736 & 0.125605 & 290.987 & 290.987 & 321.344 \\
\end{tabular}

    \label{tab:probe_sweep}
\end{table}

\subsection{Scaling studies}
\label{subsec:scaling}

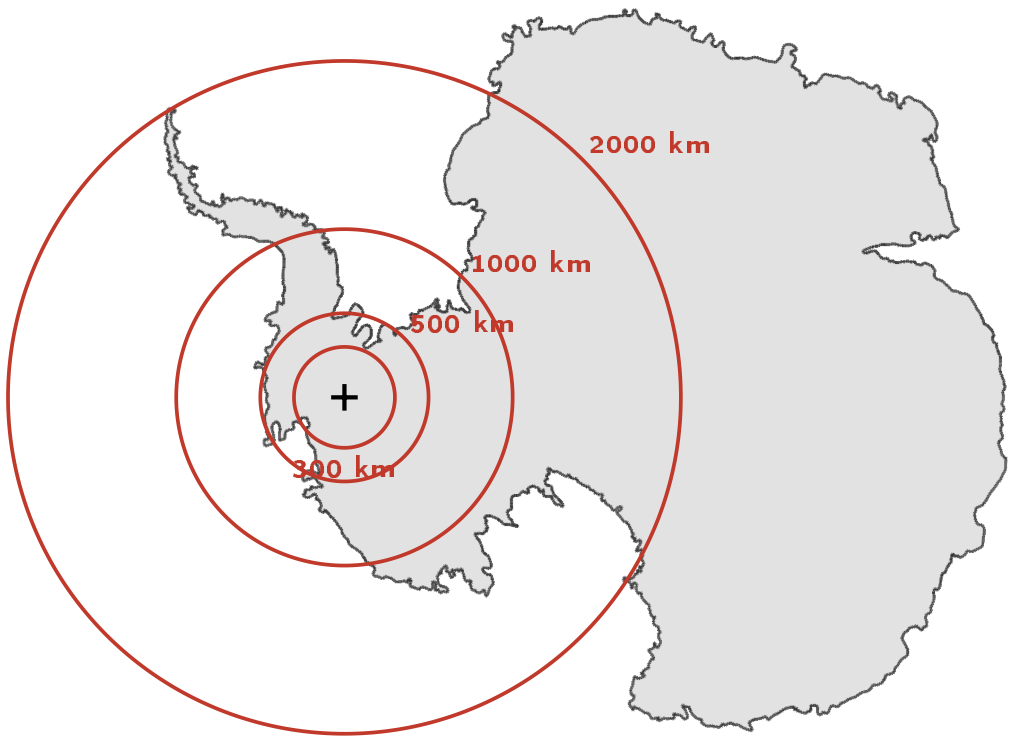
\begin{figure}[t!]
    \centering
    \begin{minipage}{0.405\linewidth}
\providecommand{\areafigwidth}{\linewidth}\providecommand{\areafigdir}{}%
\definecolor{areared}{HTML}{C0392B}%
\begin{tikzpicture}
\begin{axis}[scale only axis, width=\areafigwidth, axis equal image, hide axis, clip=false, xmin=-3415.0, xmax=2576.6, ymin=-2190.0, ymax=2173.8]
\addplot graphics[xmin=-2465.4, xmax=2576.6, ymin=-2146.9, ymax=2173.8] {\areafigdir area_map_continent.png};
\addplot[areared, line width=0.7pt, domain=0:360, samples=181, smooth] ({-1375.0 + 300.0*cos(x)}, {-150.0 + 300.0*sin(x)});
\node[font=\tiny, text=areared, anchor=north, inner sep=1pt] at (axis cs:-1375.0,-450.0) {300 km};
\addplot[areared, line width=0.7pt, domain=0:360, samples=181, smooth] ({-1375.0 + 500.0*cos(x)}, {-150.0 + 500.0*sin(x)});
\node[font=\tiny, text=areared, anchor=south west, inner sep=1pt] at (axis cs:-1021.4,203.6) {500 km};
\addplot[areared, line width=0.7pt, domain=0:360, samples=181, smooth] ({-1375.0 + 1000.0*cos(x)}, {-150.0 + 1000.0*sin(x)});
\node[font=\tiny, text=areared, anchor=south west, inner sep=1pt] at (axis cs:-667.9,557.1) {1000 km};
\addplot[areared, line width=0.7pt, domain=0:360, samples=181, smooth] ({-1375.0 + 2000.0*cos(x)}, {-150.0 + 2000.0*sin(x)});
\node[font=\tiny, text=areared, anchor=south west, inner sep=1pt] at (axis cs:39.2,1264.2) {2000 km};
\addplot[only marks, mark=+, mark size=2.5pt, line width=0.8pt, black] coordinates {(-1375.0,-150.0)};
\end{axis}
\end{tikzpicture}%
\end{minipage}\hfill
    \begin{minipage}{0.585\linewidth}\scriptsize\renewcommand{\arraystretch}{1.2}\setlength{\tabcolsep}{3pt}
\begin{tabular}{l c c c c c}
\hline
radius [km] & 300 & 500 & 1000 & 2000 & cont. \\
area [Mkm$^2$] & 0.28 & 0.70 & 1.78 & 4.33 & 11.95 \\
parameters & 22.3k & 67.4k & 176k & 656k & 1.19M \\
\hline
\multicolumn{6}{l}{$\mathrm{qcE}$ after $\nprobe$:} \\
$\nprobe = 10$ & 0.498 & 0.463 & 0.459 & 0.470 & 0.454 \\
$\nprobe = 25$ & 0.294 & 0.270 & 0.275 & 0.301 & 0.285 \\
$\nprobe = 55$ & 0.157 & 0.154 & 0.162 & 0.172 & 0.172 \\
$\nprobe = 100$ & 0.111 & 0.098 & 0.105 & 0.122 & 0.125 \\
\hline
decay rate & $-0.67$ & $-0.68$ & $-0.64$ & $-0.60$ & $-0.57$ \\
fallback & 23\% & 17\% & 16\% & 19\% & 21\% \\
\hline
\end{tabular}
\end{minipage}
    \caption{Area scalability study: we cut out discs of increasing area from the Antarctica mesh, and construct the LGPSF Hessian approximation on each one. Natural traction-free boundary conditions (free standing stress-free ice cliff) are used on the cut boundaries. Left: illustration of the four discs which cut out the subdomains. Right: qcE for the symmetrized sparse LGPSF Hessian approximation on each cut-out subdomain, computed from 100 held-out probes.}
    \label{fig:area}
\end{figure}

Here, we study how the accuracy and cost of the LGPSF preconditioner scale with mesh refinement (Table~\ref{tab:mesh}), the regularization parameter (Table~\ref{tab:kappa}), and the area of the ice sheet (Figure~\ref{fig:area}).

For the mesh refinement study (Table~\ref{tab:mesh}), we interpolate the $\gamma=10^{-2}$ MAP from the M40 mesh onto the coarser meshes M50, M75, and M150 illustrated in Figure~\ref{fig:meshes}. The qcE of the LGPSF approximation increases mildly from M150 to M75, then remains stable across the finer meshes. Spectral accuracy of the LGPSF preconditioner improves with mesh refinement: the condition number $\kappa$ of the LGPSF preconditioned Hessian drops by a factor of $2.5$ from the coarsest to the finest mesh. Under regularization preconditioning, $\kappa$ is stable across meshes but far larger than $\kappa$ for LGPSF (millions versus hundreds). The rank of the LGPSF approximation is roughly $15{,}000$ on all meshes except M150, where undermeshing lowers it to between $12{,}000$ and $13{,}000$.

Table~\ref{tab:mesh} also shows how the cost of the LGPSF build scales as the mesh is refined. The number of MPI nodes is chosen so that the number of parameters per MPI rank is similar across meshes. The cost of the Hessian probes decreases as the mesh is refined, indicating excellent scaling of the Stokes solves. The row fits become more expensive because finer meshes have more degrees of freedom per window, but they remain the cheapest component. More aggressive coarsening would reduce row fit costs on finer meshes. Converting the sparse LGPSF approximation to global low-rank format is the most expensive component on all meshes except M150, and this cost grows considerably with refinement. For problems that are larger or of higher rank than the continental scale, rank $15{,}000$ problem considered here, other compressed matrix formats such as hierarchical matrices may be worth pursuing.

\begin{table}[h]
    \centering
    \caption{Mesh scalability of the LGPSF Hessian approximation. For each of the four meshes of Figure~\ref{fig:meshes}, the Hessian approximation is constructed at the interpolated $\gamma = 10^{-2}$ MAP. 
    Nodes: The number of compute nodes used (48 MPI ranks per node).
    Parameters per rank: the number of basal degrees of freedom per MPI rank.
    qcE: the approximation quality computed using 100 held-out probes. 
    Decay rate: The fitted slope of $\log$ qcE against $\log \nprobe$.
    Fallback: the share of rows for which cross-validation selected an initial guess ellipsoid rather than a fitted ellipsoid at $\nprobe=100$. 
    GLR rank: the matrix rank of the misfit component of the LGPSF Hessian approximation.
    $\kappa$: The condition number of the Gauss-Newton Hessian preconditioned by the regularization term (REG) or the LGPSF Hessian approximation (LGPSF55). 
    Probes: time spent computing probes. 
    LG-PSF fits: time spent fitting rows with the LGPSF model.
    GLR stage: time spent forming the global low-rank approximation after row fits completed.
    All reported numbers in the last two blocks of the table correspond to the $\nprobe=55$ build.
    All timings are in seconds.}
    {\footnotesize\begin{tabular}{l c c c c}
\toprule
mesh & M150 & M75 & M50 & M40 \\
\midrule
basal parameters & 163,305 & 409,545 & 805,011 & 1,190,403 \\
nodes / MPI ranks & 3 / 144 & 8 / 384 & 16 / 768 & 24 / 1152 \\
parameters per MPI rank & 1,134 & 1,067 & 1,048 & 1,033 \\
\midrule
\multicolumn{5}{l}{$\mathrm{qcE}$ after $\nprobe$:} \\
$\nprobe = 10$ & 0.368 & 0.411 & 0.438 & 0.454 \\
$\nprobe = 25$ & 0.225 & 0.253 & 0.268 & 0.285 \\
$\nprobe = 55$ & 0.122 & 0.157 & 0.167 & 0.172 \\
$\nprobe = 100$ & 0.089 & 0.120 & 0.137 & 0.125 \\
decay rate & ${-0.63}$ & ${-0.54}$ & ${-0.52}$ & ${-0.57}$ \\
fallback & 19\% & 15\% & 18\% & 21\% \\
\midrule
GLR rank, $\nprobe = 55$ & 12,749 & 15,181 & 15,728 & 15,694 \\
$\kappa$, REG (GN) & $1.7{\times}10^{6}$ & $1.7{\times}10^{6}$ & $1.7{\times}10^{6}$ & $1.6{\times}10^{6}$ \\
$\kappa$, LGPSF55 (GN) & 480 & 448 & 262 & 190 \\
\midrule
\multicolumn{5}{l}{build wall at $\nprobe = 55$ [s]:} \\
probes & 578 & 473 & 424 & 347 \\
LG-PSF fits & 58 & 86 & 135 & 219 \\
GLR stage & 491 & 742 & 1015 & 1788 \\
total & 1128 & 1306 & 1584 & 2373 \\
\bottomrule
\end{tabular}
}
    \label{tab:mesh}
\end{table}

For the regularization study (Table~\ref{tab:kappa}), we fix the basal friction at the $\gamma=10^{-2}$ MAP, so that the misfit term in the Hessian is fixed, and vary the regularization parameter $\gamma$. We compare $\kappa$ under regularization preconditioning and under LGPSF preconditioning with $10$, $25$, $55$, and $100$ probes. For all preconditioners, $\kappa$ increases as $\gamma$ decreases. However, for LGPSF $\kappa$ remains far smaller. As $\gamma$ decreases from $10^0$ to $10^{-3}$, $\kappa$ grows from $1.6 \times 10^4$ to $1.6 \times 10^7$ under regularization preconditioning, and from $5.0$ to $1.5 \times 10^{3}$ under LGPSF preconditioning with $55$ probes.

\begin{table}[h]
    \centering\footnotesize
    \caption{Preconditioned condition numbers. The $\gamma$ columns show the condition numbers $\kappa = \lambda_\text{max}/\lambda_\text{min}$ of the preconditioned Gauss-Newton Hessian, $(\Hmisdisc+\Hregdisc)\mathbf{v}=\lambda (\Happmisdisc+\Hregdisc)\mathbf{v}$. Here, $\Happmisdisc$ is either the LGPSF misfit Hessian approximation, or zero for regularization preconditioning. 
    The data-misfit Hessian is evaluated at the MAP corresponding to $\gamma=10^{-2}$ (bold) and held fixed, while $\Hregdisc$ includes the varying regularization parameter $\gamma$. qcE: the approximation quality computed using 5 held-out probes.}
    \begin{tabular}{lc|rrrr}
preconditioner & qcE & $\gamma = 10^{0}$ & $\gamma = 10^{-1}$ & $\boldsymbol{\gamma = 10^{-2}}$ & $\gamma = 10^{-3}$ \\ \hline
REG ($\lambda_{\min} := 1$) & --- & 1.6e+04 & 1.6e+05 & 1.6e+06 & 1.6e+07 \\
LGPSF10 & 0.44 & 27.5 & 180 & 1.13e+03 & 5.69e+03 \\
LGPSF25 & 0.30 & 10.2 & 66.6 & 526 & 3.09e+03 \\
LGPSF55 & 0.18 & 5 & 27.2 & 190 & 1.51e+03 \\
LGPSF100 & 0.13 & 5.01 & 16 & 125 & 957 \\
\hline
\end{tabular}

    \label{tab:kappa}
\end{table}

For the area study (Figure~\ref{fig:area}), we cut the Antarctic mesh with discs of increasing radius. The resulting domains have area ranging from $0.28$ million km$^2$ (radius $300$ km) to $11.95$ million km$^2$ (the whole continent). On the artificial boundaries created by the cuts, we impose natural traction-free conditions (free standing stress-free ice cliffs). We restrict the $\gamma=10^{-2}$ MAP basal friction to each subdomain, and build LGPSF approximations with $10$, $25$, $55$, and $100$ probes. The qcE values are stable across subdomain areas, showing that the LGPSF method is scalable with respect to the ice sheet area. In contrast, low-rank methods require more Hessian vector products for larger areas, because the rank grows with area.

\FloatBarrier

\section{Conclusions}
\label{sec:conclusion}

We presented a Laguerre--Gaussian point spread function (LGPSF) method for approximating the data-misfit Gauss--Newton Hessian in large-scale ice-sheet inverse problems. The method exploits spatial localization of Hessian impulse responses and requires access to the Hessian only through Hessian-vector products. Unlike our earlier PSF method, which interpolates impulse responses computed at selected points, LGPSF fits each impulse response independently using LG modes in local ellipsoid coordinates. The ellipsoid parameters accommodate spatial variation in length scale and anisotropy, while higher-order modes capture departures from a Gaussian profile. The coefficients and ellipsoid parameters are determined through small, independent least-squares problems using Hessian-vector products with random vectors as training data.

The fitted impulse responses are used to assemble a sparse Hessian approximation, from which a global low-rank representation of the regularization-preconditioned data-misfit Hessian is constructed. This construction uses inexpensive products with the sparse approximation and requires no additional linearized Stokes solves. Thus, the number of expensive Stokes solves needed to build the approximation is governed by the complexity of the individual impulse responses rather than the global Hessian rank. The timing breakdown in Figure~\ref{fig:build_cost} identifies opportunities for further reducing the preconditioner construction cost. Future work will focus on optimizing the parallel implementation of the global low-rank approximation, particularly the sparse matrix-vector products and orthogonalization routines.

We demonstrated the method on inversion for the basal friction field beneath the Antarctic ice sheet, using surface velocity observations and a nonlinear full-Stokes model with approximately 1.2 million basal parameters. The resulting preconditioner clusters the Hessian spectrum and substantially reduces the computational cost relative to regularization-based preconditioning. In a representative comparison, LGPSF reduced the relative gradient norm to $4.1\times10^{-7}$ of its initial value in 314 total conjugate gradient iterations and 6.2 hours, including preconditioner construction, whereas regularization-based preconditioning reduced it only to $2.4\times10^{-2}$ of its initial value in 3,323 iterations within its 48-hour computational budget. Additional numerical experiments showed that approximation accuracy remained stable under mesh refinement and increasing domain area for a fixed number of Hessian-vector products. Under mesh refinement, the condition number of the preconditioned Hessian in fact decreased. These results demonstrate the potential of localized Hessian approximation for inverse problems in which many parameter directions are informed by the data and conventional global low-rank constructions are expensive.

Future work will extend this approach to Bayesian ice-sheet inverse problems. Hessian information is central to local Gaussian approximations of the posterior and to efficient sampling methods~\cite{PetraMartinStadlerEtAl14,KimEtAl23}. In particular, the inverse Hessian of the negative log posterior at the maximum a posteriori point defines the covariance of the Laplace approximation, while local Hessian approximations can be used to construct proposals for Markov chain Monte Carlo sampling. The LGPSF method supports efficient application of approximate Hessian inverses and covariance factors, providing a computational basis for these methods in the high-rank regime.

\section{Acknowledgments}

The numerical implementations in this work build upon
\texttt{ymir}, a scalable nonlinear Stokes solver for
ice-sheet flow originally developed by Tobin Isaac as
part of his doctoral research at The University of Texas
at Austin~\cite{Isaac15,IsaacStadlerGhattas15}. We thank Tobin Isaac for helping us get up to speed with ymir, and for other helpful discussions.
We thank Nicole Aretz for helpful discussions.
Noemi Petra acknowledges support from the U.S. Department of Energy, Grant DE-SC0026360.
This work was supported by the U.S. Department of Energy, Office of Science (SC), Advanced Scientific Computing Research (ASCR), Competitive Portfolios Project, PIONEER: Program for Intelligent Optimization for Next-generation Experiments, Exploration, and Research, under Contract DE-AC02-06CH11357. This work was also partially supported by DOE ASCR grant DE-SC0023171.
The authors acknowledge the Texas Advanced Computing Center (TACC) at The University of Texas at Austin for providing HPC resources that have contributed to the research results reported within this paper. URL: \url{http://www.tacc.utexas.edu}.
Release number LLNL-JRNL-2027672-DRAFT.

\section{Generative AI use declaration}

During the preparation of this work the authors used Claude code extensively to write code. Claude and ChatGPT were also used to critique paper drafts and suggest improvements, and check consistency between the content of the paper and the implementation. Initial drafts of the figure captions were generated by Claude, then re-written from scratch by the authors before inclusion in the paper. All other content in the paper was initially drafted by the authors. Suggestions from AI critiques were incorporated on a case-by-case basis after careful review and editing, similar to the way one incorporates suggestions from a human colleague or reviewer. The authors take full responsibility for the content of the published article. 

\appendix

\section{Code, data, and reproducibility}

The LGPSF method is implemented in the following public C++ libraries, all under \texttt{github.com/NickAlger}: 
\begin{itemize}
\item \texttt{ellipsoid\_tree}\footnote{\url{https://github.com/NickAlger/ellipsoid_tree}} is used to perform spatial and geometric operations with large numbers of ellipsoids.
\item \texttt{lgpsf}\footnote{\url{https://github.com/NickAlger/lgpsf}} implements the LGPSF row fit procedure. It depends on \texttt{ellipsoid\_tree}.
\item \texttt{lgpsf-hessian}\footnote{\url{https://github.com/NickAlger/lgpsf-hessian}} provides the complete distributed-memory pipeline (probing adaptivity, row fits, global low-rank construction, and downstream operations) behind a thin C interface. It operates based on user-supplied Hessian-vector products. It depends on \texttt{lgpsf}.
\end{itemize}
Antarctic inversion uses the ice-sheet code \texttt{ymir-uqice} (not publicly available), which calls \texttt{lgpsf-hessian}. Content specific to the paper is contained in \texttt{lgpsf-antarctica}\footnote{\url{https://github.com/NickAlger/lgpsf-antarctica}}. This includes run scripts and flags, logs and output data for every run, and commit tags.
Without access to \texttt{ymir-uqice}, a reader can regenerate every figure and table from the stored data (Texas Data Repository, doi:\href{https://doi.org/10.18738/T8/NTOOUN}{10.18738/T8/NTOOUN}~\cite{lgpsfantarcticadata}) with \texttt{make}, check that the stored data match recorded checksums, and use \texttt{ellipsoid\_tree}, \texttt{lgpsf} and \texttt{lgpsf-hessian} on their own problems.
With access to \texttt{ymir-uqice}, the runs can be repeated: check out the tagged commits, build with the provided scripts, and submit the provided job scripts. The reported runs used a combined total of roughly $5{,}400$ node hours.
Newton paths are not bitwise reproducible under changes of MPI rank count or floating-point rounding, so some variation should be expected.

\section{Forward problem model and setup details}
\label{sec:appendixA}

In this appendix, we provide additional details on the forward
ice-sheet model introduced in Section~\ref{sec:forward},
specifically on the hydrostatic pressure decomposition, the
temperature-dependent rheology, and the construction of the
prescribed temperature field.

As in~\cite{IsaacStadlerGhattas15}, we decompose the physical
pressure $\tilde p$ as
\begin{equation}
    \tilde p=p+p_h,
\end{equation}
where $p$ is the dynamic pressure introduced in
Section~\ref{sec:forward}, and $p_h$ is a hydrostatic pressure
field computed from the ice geometry. This decomposition
removes the dominant hydrostatic contribution from the Stokes
solve and allows the numerical method to resolve the smaller
pressure variations associated with ice deformation and flow.
It is particularly useful for efficient and scalable solution
of the nonlinear Stokes equations on continental-scale ice
sheets~\cite{IsaacStadlerGhattas15}. With this pressure
decomposition, the forcing term in~\eqref{eq:momentum} is
\begin{equation}
    \gbf f=-\rho g\,\gbf e_v-\gbf{\nabla}p_h,
\end{equation}
where $\rho$ is the ice density, $g$ is gravitational
acceleration, and $\gbf e_v$ is the local upward vertical
unit vector. As in~\cite{IsaacStadlerGhattas15}, the
hydrostatic pressure field $p_h$ is computed once, prior
to the inversion, by solving
\begin{align}
-\Delta p_h &=0 &&\text{in }\Omega, \label{eq:ph}\\
p_h&=\rho g(s-h)
&&\text{on }\Gammat\cup\Gammaf, \nonumber\\
\gbf{\nabla}p_h\cdot\gbf n
&=-\rho g\,\gbf e_v\cdot\gbf n
&&\text{on }\Gammab, \nonumber\\
\gbf{\nabla}p_h\cdot\gbf n&=0
&&\text{on }\Gammag. \nonumber
\end{align}
Here $s$ is the ice-surface elevation, and $h$ denotes
the height above the WGS84 reference ellipsoid.
The physical Cauchy stress tensor is obtained by adding
the hydrostatic contribution $-p_h\gbf I$ to the dynamic
stress tensor defined in~\eqref{eq:dynamic_stress}.

The rate factor $A$ appearing in Glen's flow law~\eqref{eq:glenslaw} depends
on the pressure-adjusted temperature $\Tstar$ according to
the Paterson--Budd relation~\cite{PatersonBudd82}, namely
\begin{equation}
\label{eq:rate_factor}
A(\Tstar)=
\begin{cases}
A_c\exp\left[-\dfrac{Q_c}{R(\Tstar+273.16)}\right],
& \Tstar<-10^\circ\mathrm C,\\[2mm]
A_w\exp\left[-\dfrac{Q_w}{R(\Tstar+273.16)}\right],
& \Tstar\geq-10^\circ\mathrm C,
\end{cases}
\end{equation}
where $R$ is the universal gas constant and $(A_c,Q_c)$
and $(A_w,Q_w)$ are the Arrhenius parameters for cold and
warm ice, respectively. In the current continental-scale
model, the pressure-adjusted temperature is computed as
\begin{equation}
\label{eq:pressure_adjusted_temperature}
\Tstar
=
\min\left(
0,\,
\max\left[
-50,\,
T-273.15+(1-\zeta_r)\rho g \hice \cpmp
\right]
\right)
\quad[^\circ\mathrm C],
\end{equation}
where $T$ is the physical temperature in Kelvin, $\hice$
is the ice thickness, $\zeta_r$ is the normalized vertical
coordinate ranging from zero at the ice base to one at the
ice surface, and $\cpmp$ is the pressure-melting
coefficient. The pressure correction accounts for the
depression of the melting temperature due to the overburden
pressure. The three-dimensional temperature field $T$ is prescribed
rather than obtained from a coupled thermomechanical Stokes
solve and is held fixed throughout the inversion.

As in our previous continental-scale
model~\cite{IsaacPetraStadlerEtAl15}, it is constructed
column-wise from the surface temperature, accumulation rate,
geothermal heat flux, ice thickness, and pressure-melting
temperature, using the thermal conductivity $k_i$ and
thermal diffusivity $\kappa$ of ice. In particular, the basal pressure-melting
temperature (in Kelvin) is
\begin{equation}
\label{eq:basal_temperature}
T_b=273.16-\rho g\cpmp\hice,
\end{equation}
and the temperature profile is obtained from an approximate
one-dimensional vertical advection--diffusion model.
The current implementation distinguishes grounded and
floating ice and different regimes determined by the
dimensionless parameter
\begin{equation}
    \alpha_T=\frac{\kappa}{a \hice},
\end{equation}
where $a$ is the surface accumulation rate expressed in
units of velocity. The resulting temperature is capped
at the prescribed maximum temperature $T_{\max}$.

The values of the physical constants and model parameters
used in the forward ice-sheet model are summarized
in~Table~\ref{tab:physical_constants}.

\begin{table}[!t]
\centering
\caption{Physical constants and model parameters used in
the forward ice-sheet model. All dimensional quantities
are reported in SI units.}
\label{tab:physical_constants}
\begin{tabular}{llrl}
\toprule
Symbol & Description & Value & Unit \\
\midrule
$\rho$ & Ice density
    & $917$ & $\mathrm{kg\,m^{-3}}$ \\
$g$ & Gravitational acceleration
    & $9.81$ & $\mathrm{m\,s^{-2}}$ \\
$n$ & Glen exponent
    & $3$ & -- \\
$\varepsilon_{\rm visc}$ & Strain-rate regularization
    & $10^{-20}$ & $\mathrm{s^{-2}}$ \\
$\beta_0$ & Reference basal friction coefficient
    & $3.168809\times10^{10}$ & $\mathrm{Pa\,s\,m^{-1}}$ \\
$R$ & Universal gas constant
    & $8.314472$ & $\mathrm{J\,mol^{-1}\,K^{-1}}$ \\
$A_c$ & Cold-ice rate prefactor
    & $3.613\times10^{-13}$ & $\mathrm{Pa^{-3}\,s^{-1}}$ \\
$Q_c$ & Cold-ice activation energy
    & $6\times10^4$ & $\mathrm{J\,mol^{-1}}$ \\
$A_w$ & Warm-ice rate prefactor
    & $1.733\times10^3$ & $\mathrm{Pa^{-3}\,s^{-1}}$ \\
$Q_w$ & Warm-ice activation energy
    & $1.39\times10^5$ & $\mathrm{J\,mol^{-1}}$ \\
$\cpmp$ & Pressure-melting coefficient
    & $9.7456\times10^{-8}$ & $\mathrm{K\,Pa^{-1}}$ \\
$k_i$ & Thermal conductivity of ice
    & $2.1$ & $\mathrm{W\,m^{-1}\,K^{-1}}$ \\
$\kappa$ & Thermal diffusivity
    & $1.09\times10^{-6}$ & $\mathrm{m^2\,s^{-1}}$ \\
$T_{\max}$ & Maximum prescribed temperature
    & $263.15$ & $\mathrm{K}$ \\
\bottomrule
\end{tabular}
\end{table}

\bibliographystyle{siam}
\bibliography{references}

\end{document}